\RequirePackage{fix-cm}
\documentclass[11pt]{article}
\usepackage[utf8]{inputenc}
\usepackage{amsmath, amssymb, amsfonts}
\usepackage{graphicx}
\usepackage{hyperref}
\usepackage{geometry}
\usepackage{amsmath,amssymb,graphicx} 
\usepackage{amsfonts,amsthm}
\usepackage{enumerate}
\usepackage[toc]{appendix}
\usepackage{hyperref}
\usepackage{fullpage}
\usepackage{tikz}
\usepackage[many]{tcolorbox}
\usepackage{bbm}
\usepackage{comment}
\newtheorem{definition}{Definition}[section]
\newtheorem{theorem}{Theorem}

\newtheorem{lemma}{Lemma}
\newtheorem{remark}{Remark}
\usepackage{comment}
\usepackage{enumitem}
\usepackage[utf8]{inputenc}
\usepackage{xcolor}
\usepackage{graphicx}
\usepackage{subcaption}
\usepackage{algorithm}
\usepackage{algpseudocode}
\usepackage{tikz}
\usepackage{nicefrac}
\usepackage[capitalise,noabbrev]{cleveref}
\usepackage{tikz}

\usepackage{authblk}

\usepackage[normalem]{ulem}
\usepackage{enumitem}
\newcommand{\di}[1]{\,\mathrm{d}#1}
\def\es{\varepsilon}
\def\tw{\widetilde{w}}
\def\p{\partial}
\def\l{L^2(\Omega)}

\def\ll{L^2((0,T);L^2(\Omega))}
\def\lh{L^2((0,T);H^1(\Omega))}
\def\md{\mathbf{D}}
\def\intqt{\int_0^T\int_\Omega}
\def\intqty{\int_0^T\int_\Omega\int_Y}
\def\dxdt{\di{x}\di{t}}
\def\dydt{\di{y}\di{x}\di{t}}

	\title{Weak Solvability and Homogenization of a Nonlinear Anisotropic Advection--Diffusion Model for Vesicle Transport}
   \author[1]{Vishnu Raveendran}
\author[2]{Thoa Thieu}
\author[2]{Liet Vo}

\affil[1]{Institute for Numerical Simulation,
University of Bonn, Germany}

\affil[2]{School of Mathematical and Statistical Sciences,
The University of Texas Rio Grande Valley,  U.S.A.}

\date{}

\begin{document}

\maketitle

\begin{abstract}

In this paper, we study a multiscale,  nonlinear anisotropic advection-diffusion model describing intracellular vesicle transport through a heterogeneous microtubule network. 
The model combines nonlinear concentration-dependent anisotropic diffusion, motor-driven advection, nonlinear intracellular production and degradation, and a nonlinear membrane exchange.
Our aim is threefold: to establish the solvability of the model, to rigorously derive the effective model, and to conduct numerical investigations.
We establish the existence of a non-negative weak solution to the microscopic problem by using a variant of the Schauder fixed-point argument and further obtain a global $L^\infty$  bound using the Moser iteration method. 
The uniqueness for the microproblem is shown in the sense of weak-strong uniqueness. 
One of the main difficulties in deriving the homogenization limit is the presence of nonlinearities in the diffusion, reaction, and boundary terms. To overcome these difficulties, we use weak and strong two-scale convergence together with suitable compactness results. In the effective model, the effective diffusion tensor is characterized by elliptic cell problems and retains the concentration dependence similar to the microscopic diffusion.
 For the numerical investigation, we introduce semi-implicit finite element schemes for both the microscopic and homogenized problems. 
 Based on the numerical experiment, we observe first-order convergence of the microscopic solution to the macroscopic solution. Furthermore, using the effective model, we numerically study the effects of anisotropic diffusion, motor-driven advection, and cytoskeletal disruption on vesicle dynamics.

\end{abstract}
\maketitle
\section{Introduction}
\label{sec:introduction}

In this paper, we introduce and analyze a multiscale nonlinear anisotropic advection-diffusion model describing intracellular vesicle transport through a microtubule network with periodic structure. Intracellular vesicle transport is an important mechanism for maintaining cellular
organization and function. In general, vesicles carry proteins, lipids, signaling
molecules, and other cargo between intracellular compartments and toward
the plasma membrane \cite{bonifacino2004}. This motion results from interaction mechanisms operating at different spatial and temporal scales that include passive diffusion in the crowded cytoplasm and motor-driven transport along microtubules \cite{BressloffNewby2013}.  Previously, Computational studies illustrated the influence of cytoskeletal network morphology on intracellular transport \cite{Ando2015}, and experimental studies shown the effects of macromolecular crowding on motor-driven cargo motion \cite{Nettesheim2020}. In pancreatic $\beta$ cells, microtubules can restrict insulin secretion by promoting granule withdrawal from the cell periphery \cite{Zhu2015}. In addition, their organization and motor-mediated transport regulate granule localization and membrane interactions \cite{Bracey2020}. The development of our multiscale continuum model for intracellular vesicle transport is motivated by the computational study \cite{ThieuHolmes2025}. We explain this model in detail in the next Section. 
Although motivated by insulin vesicle transport, the proposed framework provides a general description of intracellular transport in heterogeneous environments.

In the present model, the anisotropy in the diffusion tensor accounts for the difference in vesicle mobility along and across the microtubules. The advection term denotes the directed transport mediated by molecular motors. 
Furthermore, the nonlinear reaction term represents local vesicle production and enzymatic degradation. The microscopic heterogeneity of the microtubule network is the reason for rapidly oscillating coefficients in the diffusion and advection terms. We introduce a small parameter $\varepsilon>0$ representing the ratio between the microscopic and macroscopic length scales. Since the direct numerical approximation of the microscopic problem becomes computationally expensive for small values of $\varepsilon$, we aim to derive an effective model that describes the macroscopic transport dynamics without explicitly resolving the microscopic structure.

From an analytical point of view, the proposed model has several mathematical challenges. The simultaneous presence of concentration-dependent nonlinear diffusion, a nonlinear production term, a nonlinear boundary exchange term, and highly oscillating coefficients makes it challenging to establish weak solvability and rigorously derive the homogenization limit.

\noindent The main mathematical contribution of this paper is threefold:

First, we establish the existence of a nonnegative, globally bounded weak solution and uniqueness in the sense of weak-strong uniqueness. To show the existence of a weak solution,  we first introduce a suitable linear auxiliary problem. We show the nonnegativity and energy estimates by choosing suitable test functions in the weak form. Later, by using the Moser iteration  method, we show the solution is globally bounded. Combining these results together with a variant of the Schauder fixed point argument \cite{Eden2022Multiscale},  we establish the existence of a nonnegative, globally bounded weak solution. With the help of a suitable Sobolev inequality, we prove the weak strong uniqueness of the solution.

Second, we rigorously derive the homogenization limit as $\es\to 0$. The main difficulty in deriving the homogenization limit is the presence of nonlinearities, especially in the diffusion term. To overcome these difficulties, we derive uniform a priori estimates and combine weak and strong two-scale convergence \cite{Allaire1992} with suitable compactness results. Moreover, we obtain the effective advection term as the average of microscopic advection, and we characterize the effective diffusion by suitable elliptic cell problems.

Third, using semi-implicit finite element schemes, we conduct numerical investigations of both the microscopic and effective models. We illustrate the computational difficulties arising when the microscopic parameter $\es$ is very small and demonstrate the need for homogenization. Through a numerical experiment, we illustrate the convergence of the microscopic solution to the solution of the homogenized equation and investigate the accuracy of the homogenized approximation. Furthermore, we investigate the influence of anisotropic diffusion, motor-driven advection, and cytoskeletal disruption on vesicle delivery and intracellular accumulation. In numerical experiments, we used the finite element method because it provides a well-established framework for the numerical approximation of parabolic problems \cite{Thomee2006}; see also  
\cite{Bringedal2016,raveendran2025strongly,nepal2024numerical} for Numerical investigations of multiscale transport and 
nonlinear diffusion problems by the finite element method.

The mathematical analysis and homogenization of nonlinear advection--diffusion models have been  studied in the literature in the context of various applications. These include particle transport \cite{raveendran2023homogenization}, heat transfer \cite{eden2024effective}, animal movement in heterogeneous environments \cite{yurk2016homogenization}, and reactive transport in porous media \cite{allaire2016upscaling}. From an analytical perspective, fixed-point methods have been widely used to establish the existence of solutions to nonlinear parabolic problems; see, for example, \cite{raveendran2025strongly,Eden2022Multiscale,nikolopoulos2026mathematical}. Establishing uniqueness of weak solutions to nonlinear diffusion problems can be challenging, weak--strong uniqueness allows us to establish uniqueness under additional regularity assumptions; see, for example, \cite{nikolopoulos2026mathematical}.

The scope of this work is not limited to the particular biological application considered here. The analytical and numerical framework is relevant to the study of a class of nonlinear advection--diffusion models with nonlinearities in the diffusion, reaction, and boundary terms, as well as oscillating coefficients in the diffusion and advection terms.

We organize the paper as follows. In Section 2, we introduce the microscopic model and describe the structure and role of the model parameters. We then present suitable assumptions on the data.
In Section 3, we first introduce the weak formulation of the microscopic problem. We then introduce an auxiliary problem and derive its properties. Subsequently, using the Schauder fixed-point argument and the auxiliary problem, we prove the existence of a non-negative, globally bounded weak solution. Moreover, we establish the weak--strong uniqueness in this section.
In Section 4, we derive uniform a priori estimates and, with the help of two-scale convergence, obtain the homogenization limit. In Section 5, using semi-implicit finite element schemes, we investigate the accuracy of the homogenization result established in Section 4 and present applications of the effective model.
Finally, in Section 6, we present our conclusions and discuss possible directions for future research.

\section{Multiscale nonlinear anisotropic advection--diffusion model}
\label{sec:model}

Let $\Omega\subset\mathbb{R}^d$, $d\in\{1,2,3\}$, be a bounded
Lipschitz domain representing a region of the cytoplasm, and let
$T>0$ be a fixed final time.
The boundary of $\Omega$ is decomposed into two open and disjoint parts, namely $\Gamma_D$ and $\Gamma_N$ with $|\Gamma_D|>0$
where a concentration is prescribed on $\Gamma_D$, and  vesicle exchange
is modeled through a nonlinear flux condition on $\Gamma_N$.

The small parameter $\es>0$ denotes the ratio between the
characteristic length scale of the microtubule network and the macroscopic
length scale of the cellular region. The unknown $u^\es$
denotes the vesicle concentration at time $t\in(0,T)$ and position
$x\in\Omega$. Its evolution is governed by the following system
\begin{subequations}
\label{eq:microscopic-model}
\begin{align}
\partial_t u^\varepsilon
-\nabla\cdot\left(
D^\varepsilon(u^\varepsilon,x)\nabla u^\varepsilon
\right)
+\nabla\cdot\left(v^\varepsilon(x)u^\varepsilon\right)
&=f(u^\varepsilon,x)
&&\text{in }(0,T)\times\Omega,
\label{eq:microscopic-model-a}\\
u^\varepsilon
&=g_D
&&\text{on }(0,T)\times\Gamma_D,
\label{eq:microscopic-model-b}\\
\mathbf{n}\cdot\left(-
D^\varepsilon(u^\varepsilon,x)\nabla u^\varepsilon
+v^\varepsilon(x)u^\varepsilon
\right)
&=-g_N(u^\varepsilon,x)
&&\text{on }(0,T)\times\Gamma_N,
\label{eq:microscopic-model-c}\\
u^\varepsilon(0,x)
&=u_0(x)
&&\text{in }\Omega.
\label{eq:microscopic-model-d}
\end{align}
\end{subequations}
Here, $\mathbf{n}$ denotes the outward unit normal on the boundary.
The three transport mechanisms in \eqref{eq:microscopic-model-a} are,
respectively, nonlinear anisotropic diffusion $D^\es$, motor-driven advection $v^\es$,
and local vesicle production and degradation $f$.
In the following, we give a detailed description of the data associated with the microscopic model.
\subsection{Periodic microscale structure}\label{subsec:periodic-structure}

Let $Y:=(0,1)^d$
be the reference periodicity cell,
the rapidly oscillating diffusion and velocity fields are assumed to have
the form
\begin{align*}
 D^\varepsilon(u,x)
=
D\left(u,\frac{x}{\varepsilon}\right),
\qquad
v^\varepsilon(x)
=
v\left(\frac{x}{\varepsilon}\right),   
\end{align*}

where $D(u,\cdot)$ and $v(\cdot)$ are $Y$-periodic.

The periodic cell $Y$ represents a local repeating arrangement of
microtubules. Although an actual intracellular network need not be exactly
periodic, this construction provides a representative microscale geometry
from which effective cell-scale transport coefficients can be derived.

\subsection{Nonlinear anisotropic diffusion}
\label{subsec:anisotropic-diffusion}

For each $y\in Y$, let $e_{\parallel}(y)$ be a unit vector tangent to the
local microtubule direction. Let $
\left\{
e_{\perp,1}(y),\ldots,e_{\perp,d-1}(y)
\right\}$
be an orthonormal basis of the subspace perpendicular to
$e_{\parallel}(y)$. Thus, $
\left\{
e_{\parallel}(y),
e_{\perp,1}(y),\ldots,e_{\perp,d-1}(y)
\right\}$
forms an orthonormal basis of $\mathbb{R}^d$.

The nonlinear concentration-dependent diffusion tensor is
defined by
\begin{align}
\label{eq:nonlinear-diffusion}
D(u,y)
=
(1+\alpha |u|^m)\left[D_{\parallel}(y)
e_{\parallel}(y)\otimes e_{\parallel}(y)
+
D_{\perp}(y)
\sum_{i=1}^{d-1}
e_{\perp,i}(y)\otimes e_{\perp,i}(y)\right],
\qquad \alpha\geq0, m\geq 1.
\end{align}
where $D_{\parallel}(y)$ and $D_{\perp}(y)$ are
parallel and transverse to the local microtubule direction, respectively.
The biologically relevant regime is
\begin{align*}
    D_{\parallel}(y)\gg D_{\perp}(y)>0,
\end{align*}
reflecting rapid motion along microtubules and restricted motion across
them.
The parameter $\alpha$ measures the strength of the concentration
dependence. The choice $\alpha=0$ gives a linear anisotropic diffusion law,
and $\alpha>0$ describes concentration-enhanced mobility. Such an
effect may represent cooperative motor recruitment or more efficient
utilization of available microtubule tracks as the local vesicle
concentration increases.

The factor $1+\alpha |u|$ accounts for concentration-enhanced transport,
and the strong contrast between $D_{\parallel}$ and $D_{\perp}$ encodes
the steric restriction of transverse motion. Moreover, the anisotropic
part of the model retains the physical effect of the microtubule geometry
even when $\alpha=0$. The exponent $m\geq 1$ controls the nonlinearity of the
concentration-dependent factor $1+\alpha|u|^m$. The choice $m=1$
gives a linear increase in mobility with concentration, whereas
$m>1$ gives a superlinear increase.

\subsection{Motor-driven advection}
\label{subsec:active-transport}

Active transport by molecular motors is represented by the periodic
velocity field
\begin{equation}
\label{eq:microscopic-velocity}
v(y)=v_{\parallel}(y)e_{\parallel}(y),
\end{equation}
where $v_{\parallel}(y)$ denotes the signed transport speed along the local
microtubule direction. Positive and negative values may be used to
distinguish motion generated by motors traveling in opposite directions,
such as kinesin- and dynein-mediated transport. More generally, in the analysis we allow bounded periodic velocity fields satisfying assumption (\ref{assumption:A2}).

\subsection{Production and degradation}
\label{subsec:reaction-term}

Local vesicle production and enzymatic degradation are described by the
saturating reaction law
\begin{align}
\label{eq:reaction-term}
f(u,x)
=
r(x)\frac{u}{1+u/K(x)}
-
d(x)\frac{u}{1+u/K_D(x)}.
\end{align}

Here, $r(x)$ is the local production rate, $K(x)$ is the corresponding
saturation concentration, $d(x)$ is the maximal degradation rate, and
$K_D(x)$ is the half-saturation concentration associated with degradation.

For small concentrations, the reaction term is approximately linear:
\[
f(u,x)
=
\left(r(x)-d(x)\right)u+\mathcal{O}(u^2).
\]
At higher concentrations, both production and degradation saturate. This
prevents the reaction mechanisms from generating unbounded rates and is
also compatible with the Lipschitz estimates used in the solvability and
homogenization analysis.

\subsection{Boundary exchange}
\label{subsec:boundary-exchange}

The Dirichlet condition on $\Gamma_D$ prescribes the vesicle concentration,
with
\[
g_D\in \mathbb{R}, \qquad g_D\geq 0.
\]
When convenient, a standard lifting may be used to reduce the analysis to
the homogeneous case $g_D=0$.

On $\Gamma_N$, vesicle exchange is governed by the saturating law
\begin{equation}
\label{eq:nonlinear-boundary-flux}
g_N(u,x)
=
\beta(x)\frac{u}{1+u}.
\end{equation}
The coefficient $\beta(x)$ specifies the maximal exchange capacity of the
membrane. This form accounts for the finite availability of receptors,
docking sites, fusion machinery, or narrow transport channels. For small
concentrations, we have $
g_N(u,x)=\beta(x)u+\mathcal{O}(u^2),$
 and for large concentrations we get $
g_N(u,x)\longrightarrow\beta(x)$
 as $u\to\infty$.

\subsection{Structural assumptions}
\label{subsec:model-assumptions}

We impose the following assumptions throughout the analysis.

\begin{enumerate}[label=\textnormal{(A\arabic*)}, ref=A\arabic*]
\item  \label{assumption:A1}
The functions $D_{\parallel}$ and $D_{\perp}$ are measurable and
$Y$-periodic. There exist constants $0<\lambda\leq\Lambda<\infty$ such that
\begin{align*}
\lambda
\leq D_{\parallel}(y),\,D_{\perp}(y)
\leq\Lambda
\qquad\text{for a.e. }y\in Y.
\end{align*}
The vector fields $e_{\parallel}$ and $e_{\perp,i}$ are measurable,
$Y$-periodic, and form an orthonormal basis of $\mathbb{R}^d$ for almost every $y\in Y$.

\item  \label{assumption:A2}
The velocity satisfies
\begin{align*}
v\in L_{\#}^{\infty}(Y;\mathbb{R}^d),
\qquad
\nabla_y\cdot v=0
\quad\text{in }Y.
\end{align*}
We denote $\|v\|_{L_{\#}^{\infty}(Y;\mathbb{R}^d)}:=M_v$.

\item  \label{assumption:A3}
The functions $r,d\in L^\infty(\Omega)$ and
$\beta\in L^\infty(\Gamma_N)$ are nonnegative. Moreover, there exist
positive constants $M_r$, $M_d$, and $M_\beta$ such that
\begin{align*}
0\leq r(x)\leq M_r,
\qquad
0\leq d(x)\leq M_d,
\qquad
0\leq\beta(x)\leq M_\beta.
\end{align*}

\item  \label{assumption:A4}
There exist constants $0<K_0\leq K_1<\infty$ such that
\begin{align*}
    K_0\leq K_D(x)\leq K(x)\leq K_1
\qquad\text{for a.e. }x\in\Omega.
\end{align*}
In addition, we assume
\begin{align*}
r(x)\geq d(x)
\qquad\text{for a.e. }x\in\Omega.
\end{align*}

\item  \label{assumption:A5}
The initial concentration satisfies
\begin{align*}
u_0\in  L^\infty(\Omega),
\qquad
u_0\geq0
\quad\text{a.e. in }\Omega.
\end{align*}
\end{enumerate}

	\section{Weak solvability of the problem}
	In this section, we introduce the concept of weak formulation to the problem \eqref{eq:microscopic-model} and discuss its solvability and uniqueness. 
	To define the weak formulation, we introduce the  functional space 
	\begin{align*}
		H:=\{u\in H^1(\Omega):u=0 \qquad\mbox{on}\quad \Gamma_D\},
	\end{align*}
	and denote $H^*$ as the dual space of $H$.
	The weak formulation of the problem is defined as:
	\begin{definition}\label{def:weak_formulation}
		We say $u^\es$ is a weak solution to the problem \eqref{eq:microscopic-model}, if $u^\es-g_D\in L^2((0,T);H)\cap H^1((0,T);H^*)$ with $u^\es(0)=u_0$ and the following integral equation satisfies
		
		\begin{align}
			\left\langle \frac{\partial u^\es}{\partial t},\phi\right\rangle_{H^*,H}+\int_{\Omega}\mathbf{D}^\es(u^\es)\nabla u^\es \nabla \phi \di{x}-\int_{\Omega}(\mathbf{v}^\es u^\es) \nabla\phi\di{x}=\int_{\Omega}f(u^\es)\phi\di{x}+\int_{\Gamma_N}g_N(u^\es)\phi \di{\sigma}
		\end{align}
		for all $\phi\in H$ and a.e. $t\in(0,T).$
	\end{definition}
	Since $g_D$ is a constant,  we can introduce $w^\es:=u^\es-g_D$ to obtain a homogeneous Dirichlet boundary condition. The resulting problem has the same weak formulation with appropriate modified nonlinearities and initial data. As the subsequent analysis proceeds along the same lines for the transformed problem, to simplify the notation, we take $g_D=0$. 
    
	\subsection{Solvability via fixed point argument}
	Here we establish the existence of a weak solution to \eqref{eq:microscopic-model} for any fixed $\es>0$, in the sense of \Cref{def:weak_formulation}. Throughout this section, $\es$ is arbitrary but fixed. Therefore, we suppress the dependence on $\es$  and write $u^\es, \mathbf{D}^\es$ and $\mathbf{v}^\es$ by $u, \mathbf{D}$ and $\mathbf{v}$ respectively. 
	We first show that the anisotropic diffusion tensor is symmetric and uniformly positive definite. 
	\begin{lemma}\label{lemma:ellipticity_condition_for_D}
		The anisotropic diffusion tensor $\mathbf{D}(u)$ satisfies 
		\begin{align*}
			\lambda |\xi|^2\leq \mathbf{D}(u)\xi\cdot\xi
		\end{align*}
		for all $\xi\in \mathbb{R}^d$. Moreover, $\mathbf{D}(u)$ is symmetric.
	\end{lemma}
	\begin{proof}
		From the definition of diffusion tensor \eqref{eq:nonlinear-diffusion}, we get
		\begin{align}\label{eq:D(u)}
			\mathbf{D}(u)=(1+\alpha |u|^m)\mathbf{A}\mathbf{A}^T
		\end{align}
		where $\mathbf{A}:=[ \sqrt{D_\parallel }e_\parallel\quad \sqrt{D_\perp} e_{\perp,1} \quad \cdots\quad \quad \sqrt{D_\perp} e_{\perp,d-1} ]$.  This immediately shows that the diffusion tensor $\mathbf{D(u)}$ is symmetric. 
		Now we show that $ \mathbf{D}(u)$ is uniformly positive definite.  We have
		\begin{align*}
			\xi^T \mathbf{D}(u) \xi&=(1+\alpha |u|^m) \xi^T \mathbf{A}\mathbf{A}^T \xi\\
			&= (1+\alpha |u|^m) (\mathbf{A}^T \xi)^T(\mathbf{A}^T \xi)\\
			&=  |\sqrt{(1+\alpha |u|^m)}(\mathbf{A}^T \xi)|^2.
		\end{align*}
		Since $(1+\alpha |u|^m)\geq 1$, and 
		$\{e_\parallel,e_{\perp,1},\cdots , e_{\perp,d-1}\}$ forms an orthonormal basis for $\mathbb{R}^d$, it follows that
		\begin{align*}
			|(\mathbf{A}^T \xi)|^2&={D_\parallel }(e_\parallel\cdot \xi)^2+\sum_{i=1}^{d-1}{D_\perp} (e_{\perp,i}\cdot \xi)^2\\
			&\geq \inf_{y\in Y}\left\{{D_\parallel(y) },{D_\perp(y)} \right\}\left((e_\parallel (y)\cdot \xi)^2+\sum_{i=1}^{d-1} (e_{\perp,i}(y)\cdot \xi)^2\right)\\
			&=\inf_{y\in Y}\left\{{D_\parallel(y) },{D_\perp(y)} \right\}|\xi|^2\\
			&\geq\lambda |\xi|^2.
		\end{align*}
		As a result, we conclude
		\begin{align*}
			\xi^T \mathbf{D}(u) \xi\geq \lambda |\xi|^2.
		\end{align*}
	\end{proof}
	Now, we show the existence of the model using the Schauder fixed-point argument (see \cite{Eden2022Multiscale,nikolopoulos2026mathematical}). 
	To use the fixed-point argument, we first introduce the following function space
	\begin{align*}
		B_M:=\{u\in L^2((0,T);H^1(\Omega)): 0\leq u\leq M\text{ and }\|u\|_{L^2((0,T);H^1(\Omega))}\leq M\}
	\end{align*}
	where $0< M$ is a constant to be fixed later (see \Cref{remark:uniform_bound_for_u}).
	To apply the Schauder fixed-point theorem, we define a map $P: B_M\rightarrow L^2((0,T);L^2(\Omega))$ such that $P(\widetilde{w}):=w$, where $w$ is the unique weak solution of the auxiliary problem:
	\begin{subequations}\label{eq:p(w)}
		\begin{align}
			\frac{\partial w}{\partial t} 
			- \nabla \cdot \left( \mathbf{D}(\widetilde{w}, x) \nabla w \right)
			+ \nabla \cdot \left( \mathbf{v}(x) w \right)
			&= f(\widetilde{w}, x), && \mbox{in}\quad (0,T)\times \Omega,  \\
			w(x,t) &= 0, && \mbox{on}\quad (0,T)\times \Gamma_D,   \\
			\mathbf{n} \cdot \left( -\mathbf{D}(\widetilde{w}, x) \nabla w
			+ \mathbf{v}(x) w \right)
			&= -g_N(\widetilde{w}, x), && \mbox{on}\quad (0,T)\times \Gamma_N,  \\
			w(x,0) &= u_0(x), && \mbox{in} \quad \Omega. 
		\end{align}
	\end{subequations}  
	By using the Schauder fixed point argument, we later show that the operator $P(\cdot)$ has a fixed point in $L^2((0,T);L^2(\Omega))$, and this fixed point is a weak solution to the microscopic model \eqref{eq:microscopic-model}. We define the weak formulation of the auxiliary problem as follows:
	\begin{definition}
		For a given $M>0$ and $\tw\in B_M $, we say $w$ is a weak solution to the problem \eqref{eq:p(w)}, if $w\in L^2((0,T);H)\cap H^1((0,T);H^*)$ with $w(0)=u_0$ and the following integral equation satisfies
		
		\begin{align}\label{eq:weak_form_linearized_problem}
			\left\langle\frac{\partial w}{\partial t},\phi\right\rangle_{H^*,H}+\int_{\Omega}\mathbf{D}(\tw)\nabla w \nabla \phi \di{x}-\int_{\Omega}(\mathbf{v}w)\cdot \nabla\phi\di{x}=\int_{\Omega}f(\tw)\phi\di{x}+\int_{\Gamma_N}g_N(\tw)\phi \di{\sigma}
		\end{align}
		for all $\phi\in H$ and a.e. $t\in (0,T).$
	\end{definition}
	In the next theorem, we establish the well-posedness and a uniform energy estimate  of the auxiliary problem.
	\begin{theorem}\label{theorem:uniform_energy_estimates_for_linearised_problem}
		For any fixed $M>0$ and $\widetilde{w}\in B_M$, there exist a unique weak solution $w\in L^2((0,T);H^1(\Omega))\cap H^1((0,T);H^*)$ for the problem \ref{eq:p(w)}, and satisfies the following energy estimates
		\begin{align*}
\|w\|_{{L^\infty((0,T);L^2(\Omega))}}+\|\nabla w\|_{\ll}&\leq C_E\\
\left\|\frac{\partial w}{\p t}\right\|_{{L^2((0,T);H^*)}}&\leq C_T
		\end{align*}
		where $C_E,C_T>0$ are constants,  $C_E>0$ is independent of both
$M$ and $\widetilde{w}$, and $C_T>0$
is independent of $\widetilde{w}$.
	\end{theorem}
	\begin{proof}
		Since $\tw\in B_M$,  we have $\|\tw\|_{L^\infty((0,T)\times\Omega)}\leq M$ thus $f(\tw)$, $g_N(\tw)$ and $\md(\tw)$ are uniformly bounded. Then the existence and uniqueness of the problem \eqref{eq:p(w)} follows directly by using \cref{lemma:ellipticity_condition_for_D} and the standard theory of linear parabolic partial differential equations (see \cite{lieberman1996second}). 
		
		To derive the energy estimates, we choose $\phi=w$ in the weak formulation \eqref{eq:weak_form_linearized_problem}, together with  \Cref{lemma:ellipticity_condition_for_D}, we obtain
		\begin{align*}
			\left\langle\frac{\partial w}{\partial t},w\right\rangle_{H^*,H}+\lambda\int_{\Omega}|\nabla w|^2 \di{x}-\frac12\int_{\Omega}\mathbf{v}\cdot \nabla(w^2) \di{x}\leq\int_{\Omega}f(\tw)w\di{x}+\int_{\Gamma_N}g_N(\tw)w \di{\sigma}.
		\end{align*}
Using Hölder's inequality followed by Young's inequality, we get

\begin{align}
    \frac12\int_{\Omega}\mathbf{v}\cdot \nabla(w^2) \di{x}&\leq M_v \|w\|_{L^2(\Omega)}\|\nabla w\|_{L^2(\Omega)}\\
    &\leq \eta \|\nabla w\|_{L^2(\Omega)}^2+\frac{M_v^2}{4\eta}\|w\|_{L^2(\Omega)}^2\label{eq:advection_estimate}.
\end{align}

		Applying Young's inequality and the above estimate,  we arrive at
		\begin{multline*}
			\frac12\frac{d}{dt}\|w\|_{L^2(\Omega)}^2+\lambda \|\nabla w\|_{L^2(\Omega)}^2\\
            \leq \frac{1}{2}\|f(\tw)\|_{\l}^2+\frac{1}{2}\|w\|_{\l}^2+\frac{1}{2}\|g_N(\tw)\|_{L^2(\Gamma_N)}^2+\frac{1}{2} \|w\|_{L^2(\Gamma_N)}^2+\eta \|\nabla w\|_{L^2(\Omega)}^2+\frac{M_v^2}{4\eta}\|w\|_{L^2(\Omega)}^2.
		\end{multline*}
		By the $\eta$-trace inequality, we obtain
		\begin{multline*}
			\frac12\frac{d}{dt}\|w\|_{L^2(\Omega)}^2+\lambda \|\nabla w\|_{L^2(\Omega)}^2
			\leq  \frac{1}{2}\|f(\tw)\|_{\l}^2+\frac{1}{2}\|w\|_{\l}^2+\frac{1}{2}\|g_N(\tw)\|_{L^2(\Gamma_N)}^2\\
			 +C_\eta\|w\|_{\l}^2+\eta\|\nabla w\|_{\l}^2+\eta \|\nabla w\|_{L^2(\Omega)}^2+\frac{M_v^2}{4\eta}\|w\|_{L^2(\Omega)}^2,
		\end{multline*}
		where $C_\eta$ is a constant coming from the trace inequality.
		Now, choosing $\eta$ small enough, yields
		\begin{align*}
			\frac{d}{dt}\|w\|_{L^2(\Omega)}^2&\leq \|f(\tw)\|_{\l}^2+(1+ 2C_\eta+\frac{M_v^2}{2\eta})\|w\|_{\l}^2+\|g_N(\tw)\|_{L^2(\Gamma_N)}^2.
		\end{align*}
		Since reaction and boundary terms are bounded independently of $M$, as a direct application of Gronwall's inequality, we deduce
		\begin{align}\label{eq:energybound1}
			\sup_{t\in(0,T)}\|w\|_{\l}^2\leq C,
		\end{align}
		and 
		\begin{align}\label{eq:energybound2}
			\|\nabla w\|_{\ll}^2\leq C,
		\end{align}
		where both the constants depend only on $\lambda,f,g,$ and $\Omega$ and independent of $M$.
		
		It remains to show that $ \left\|\frac{\partial w}{\p t}\right\|_{{L^2((0,T);H)}}$ is bounded. For that, we use the following definition
		\begin{align*}
			\left\|\frac{\partial w}{\p t}\right\|_{{L^2((0,T);H^*)}}&=\sup_{\|\phi\|_ {L^2((0,T);H)}\leq 1}\int_0^T\left\langle \frac{\partial w}{\p t},\phi\right\rangle_{H^*,H}\di{t}\\
			&=-\int_0^T\int_{\Omega}\mathbf{D}(\tw)\nabla w \nabla \phi \di{x}+\int_0^T\int_{\Omega}(\mathbf{v}w)\nabla\phi\di{x}\\&\hspace{4cm}+\int_0^T\int_{\Omega}f(\tw)\phi\di{x}+\int_0^T\int_{\Gamma_N}g_N(\tw)\phi \di{\sigma}\\
			&\leq C (1+\|w\|_{\ll}^2+\|\nabla w\|_{\ll}^2+\|\phi\|_{\lh})
		\end{align*}
		From the aforementioned inequality and \eqref{eq:energybound1}, \eqref{eq:energybound2}, we get
		\begin{align*}
			\left\|\frac{\partial w}{\p t}\right\|_{{L^2((0,T);H^*)}}\leq C.
		\end{align*}
		
	\end{proof}
	We proceed to show that the solution to the auxiliary problem is nonnegative.
	\begin{theorem}\label{lemma:positivity}
		For any fixed $M>0$ and $\tw\in B_M$, the corresponding solution $w$ to the auxiliary problem is nonnegative for a.e. $(t,x)\in (0,T)\times \Omega$.
	\end{theorem}
	\begin{proof}
		We first show that $f(\tw)\geq 0$  in $(0,T)\times \Omega$. If $\tw(t,x)= 0$, at some $(t,x)\in(0,T)\times\Omega$, clearly $f(\tw)=0$. Assume $\tw(t,x)>0$, then from the assumption (\ref{assumption:A4}), we have 
		\begin{align*}
			\frac{d(x)}{K(x)}\leq \frac{r(x)}{K_D(x)}.
		\end{align*}
		That leads to,
		\begin{align*}
			\frac{\tw(t,x)d(x)}{K(x)}&\leq \frac{\tw(t,x)r(x)}{K_D(x)},\\
			d(x)+\frac{\tw(t,x)d(x)}{K(x)}&\leq r(x)+\frac{\tw(t,x)r(x)}{K_D(x)},\\
			d(x)\left(1+\frac{\tw(t,x)}{K(x)}\right)&\leq r(x)\left(1+\frac{\tw(t,x)}{K_D(x)}\right),\\
			d(x)\,\frac{\tw}{1 + \frac{\tw}{K_D(x)}}&\leq r(x)\,\frac{\tw}{1 + \frac{\tw}{K(x)}}.
		\end{align*}
		Therefore, $f(\tw)\geq 0$ a.e. $(t,x)\in (0,T)\times \Omega$. Since $\beta(x)\geq0$, it is immediate that $g_N(\tw)\geq 0$ for a.e. in $(t,x)\in (0,T)\times \Gamma_N$.
		
		Now, we show that the  solution to the auxiliary problem is nonnegative. We define $w^+:=\sup\{w,0\}$ and $w^-:=\sup\{-w,0\}$. Consider the weak formulation \eqref{eq:weak_form_linearized_problem}, use the structure $w=(w^+-w^-)$ and choose the test function $\phi=w^-$, we get 
		\begin{multline*}
			\left\langle\frac{\partial (w^+-w^-)}{\partial t},w^- \right\rangle_{H^*,H}+\int_{\Omega}\mathbf{D}(\tw)\nabla (w^+-w^-) \nabla w^- \di{x}-\int_{\Omega}(\mathbf{v}(w^+-w^-))\nabla w^-\di{x}\\
			=\int_{\Omega}f(\tw)w^-\di{x}+\int_{\Gamma_N}g_N(\tw)w^- \di{\sigma}.
		\end{multline*}
		It follows that
		\begin{multline*}
			- \left\langle\frac{\partial w^-}{\partial t},w^- \right\rangle_{H^*,H}-\int_{\Omega}\mathbf{D}(\tw)\nabla w^- \nabla w^- \di{x}+\int_{\Omega}(\mathbf{v}w^-)\nabla w^-\di{x}
			\\=\int_{\Omega}f(\tw)w^-\di{x}+\int_{\Gamma_N}g_N(\tw)w^- \di{\sigma}.
		\end{multline*}
		Using the positivity property of $f(\tw)$, $g_N(\tw)$, Lemma \eqref{lemma:ellipticity_condition_for_D} and  similar arguments that lead to \eqref{eq:advection_estimate}, we obtain
		\begin{align*}
			-\frac{1}{2}\frac{d}{dt}\int_\Omega (w^-)^2\di{x}-\lambda\int_{\Omega} |\nabla w^-|^2\di{x}\geq 
-\int_\Omega vw^-\cdot\nabla w^-\di{x},
		\end{align*}
        and
        \begin{align*}
            \frac{1}{2}\frac{d}{dt}\int_\Omega (w^-)^2\di{x}+\lambda\int_{\Omega} |\nabla w^-|^2\di{x}\leq \frac{\lambda}{2}\int_{\Omega} |\nabla w^-|^2\di{x}+\frac{M_v^2}{2\lambda}\int_\Omega (w^-)^2\di{x}.
        \end{align*}
        This leads to 
          \begin{align*}
            \frac{1}{2}\frac{d}{dt}\int_\Omega (w^-)^2\di{x}\leq \frac{M_v^2}{2\lambda}\int_\Omega (w^-)^2\di{x}.
        \end{align*}
		Now, from Grönwall's inequality, we obtain
		\begin{align*}
			\|w^-(t)\|_{L^2(\Omega)}\leq C\|w^-(0)\|_{L^2(\Omega)}.
		\end{align*}
		Since $u_0$ is a nonnegative function, $w^-(0)=0$, therefore we get $w^-\equiv 0.$ 
	\end{proof}
	In the preceding theorem, we derived a lower bound for $w$. We now turn to deriving a global uniform $L^\infty$ bound for the solution of the microscopic problem.
	\begin{theorem}\label{lemma:uniform_bound}
		For any fixed $M>0$ and $\tw\in B_M$, the corresponding solution to the auxiliary problem $w\in L^\infty((0,T)\times\Omega)$ and satisfies the bound 
		\begin{align}
			\|w\|_{L^\infty((0,T)\times\Omega)}\leq C \max \{1,C_E,\|u_0\|_{L^{\infty}(\Omega)}\},
		\end{align}
		where $C>0$ independent of $M$ and $\tw$.
	\end{theorem}
	\begin{proof}
		We use the Moser iteration method to obtain the required uniform bound.
		Let $p>2$, consider the weak formulation \eqref{eq:weak_form_linearized_problem} and choose the test function $\phi=w^{p-1}$. Strictly speaking, the use of $\phi=w^{p-1}$ requires an approximation by admissible truncated test functions. Since this procedure is standard, we omit its details and proceed directly with $\phi=w^{p-1}$ for simplicity of presentation.
		\begin{multline}\label{eq:test_with_wp}
			\left\langle\frac{\partial w}{\partial t}w^{p-1} \right\rangle_{H^*,H}+\int_{\Omega}\mathbf{D}(\tw)\nabla w \nabla (w^{p-1}) \di{x}-\int_{\Omega}(\mathbf{v}w)\nabla(w^{p-1})\di{x}\\=\int_{\Omega}f(\tw)w^{p-1}\di{x}+\int_{\Gamma_N}g_N(\tw)w^{p-1} \di{\sigma}.
		\end{multline}
Observe that, 
        \begin{align*}
            \int_{\Omega}(\mathbf{v}w)\nabla(w^{p-1})\di{x}&=(p-1)\int_{\Omega}\mathbf{v}w^{(p-1)}\nabla w\di{x}\\
            &=\frac{2(p-1)}{p}\int_{\Omega}\mathbf{v} w^{\frac{p}{2}}\nabla (w^{\frac{p}{2}})\di{x}
        \end{align*}
Therefore, 
\begin{align*}
    \left|\int_{\Omega}(\mathbf{v}w)\nabla(w^{p-1})\di{x}\right|\leq \frac{2(p-1)}{p} M_v \|w^{\frac{p}{2}}\|_{L^2(\Omega)}\|\nabla (w^{\frac{p}{2}})\|_{L^2(\Omega)}.
\end{align*}
Using Young's inequality yields
\begin{align*}
    \left|\int_{\Omega}(\mathbf{v}w)\nabla(w^{p-1})\di{x}\right|\leq \frac{2\lambda(p-1)}{p^2}\|\nabla (w^{\frac{p}{2}})\|_{L^2(\Omega)}^2+ M_v^2 \frac{(p-1)}{2\lambda} \|w^{\frac{p}{2}}\|_{L^2(\Omega)}^2.
\end{align*}
        
		Using the preceding estimate and rearranging terms in \eqref{eq:test_with_wp}, leads to
		\begin{multline*}
			\frac1p\frac{d}{dt}\int_\Omega w^p\di{x}+\frac{4(p-1)}{p^2}\int_{\Omega}\mathbf{D}(\tw)\nabla (w^{\frac{p}{2}}) \nabla (w^{\frac{p}{2}})  \di{x}\\
            \leq \int_{\Omega}f(\tw)w^{p-1}\di{x}+\int_{\Gamma_N}g_N(\tw)w^{p-1} \di{\sigma}+\frac{2\lambda(p-1)}{p^2}\|\nabla (w^{\frac{p}{2}})\|_{L^2(\Omega)}^2+ M_v^2 \frac{(p-1)}{2\lambda} \|w^{\frac{p}{2}}\|_{L^2(\Omega)}^2.
		\end{multline*}
		Furthermore, using \Cref{lemma:ellipticity_condition_for_D}, we get
		\begin{multline*}
			\frac1p\frac{d}{dt}\int_\Omega w^p\di{x}+\frac{2\lambda (p-1)}{p^2}\int_{\Omega}|\nabla (w^{\frac{p}{2}})|^2  \di{x}\\
            \leq\int_{\Omega}f(\tw)w^{p-1}\di{x}+\int_{\Gamma_N}g_N(\tw)w^{p-1} \di{\sigma}+ M_v^2 \frac{(p-1)}{2\lambda} \|w^{\frac{p}{2}}\|_{L^2(\Omega)}^2.
		\end{multline*}
		Therefore
		\begin{multline*}
			\frac{d}{dt}\int_\Omega w^p\di{x}+\frac{2\lambda (p-1)}{p}\int_{\Omega}|\nabla (w^{\frac{p}{2}})|^2  \di{x}\\
            \leq p\int_{\Omega}f(\tw)w^{p-1}\di{x}+p \int_{\Gamma_N}g_N(\tw)w^{p-1} \di{\sigma}+ M_v^2 \frac{p(p-1)}{2\lambda} \|w^{\frac{p}{2}}\|_{L^2(\Omega)}^2.
		\end{multline*}
		Since $d(x),\tw,K_D(x)\geq 0$, from the definitions of $f(\cdot)$, we have
		\begin{align*}
			|f(\tw)|&\leq |r(x)|\frac{|K(x)\tw|}{|K(x)+\tw|}\\
			&\leq M_rK_1.
		\end{align*}
		Similarly, from the definition of  $g(\cdot)$, we get 
		\begin{align*}
			\|g_N(\tw)\|_{L^\infty((0,T)\times\p\Omega)}\leq |\beta(x)|\leq M_{\beta}.
		\end{align*}
		This yields,
		\begin{align*}
			\int_{\Omega}f(\tw)w^{p-1}\di{x}+&\int_{\Gamma_N}g_N(\tw)w^{p-1} \di{\sigma}\\
            &\leq K_1 M_r\left(\frac{|\Omega|}{p}+\frac{p-1}{p}\int_\Omega w^p \di{x}\right)+M_{\beta}\left(\frac{|\p\Omega|}{p}+\frac{p-1}{p}\int_{\p\Omega} w^p \di{\sigma}\right)\\
			&= K_1M_r\left(\frac{|\Omega|}{p}+\frac{p-1}{p}\|w^\frac p2\|_{\l}^2\right)+M_{\beta}\left(\frac{|\p\Omega|}{p}+\frac{p-1}{p}\|w^\frac p2\|_{L^2(\Gamma_N)}^2\right),
		\end{align*}
		and 
		\begin{multline*}
			p\int_{\Omega}f(\tw)w^{p-1}\di{x}+p\int_{\Gamma_N}g_N(\tw)w^{p-1} \di{\sigma}\\
			\leq K_1M_r\left({|\Omega|}+{(p-1)}\|w^\frac p2\|_{\l}^2\right)+M_{\beta}\left({|\p\Omega|}+({p-1})\|w^\frac p2\|_{L^2(\Gamma_N)}^2\right).
		\end{multline*}
		Using the trace inequality, for $\eta>0$, we get
		\begin{multline*}
			p\int_{\Omega}f(\tw)w^{p-1}\di{x}+p\int_{\Gamma_N}g_N(\tw)w^{p-1} \di{\sigma}
			\\     \leq K_1M_r\left({|\Omega|}+{(p-1)}\|w^\frac p2\|_{\l}^2\right)+M_{\beta}\left({|\p\Omega|}+({p-1})(\eta \|\nabla (w^{\frac{p}{2}})\|_{\l}^2+C_\eta \| (w^{\frac{p}{2}})\|_{\l}^2)\right).
		\end{multline*}
		Now, choosing $\eta=\frac{2\lambda}{(1+M_{\beta})p}$, we get $C_\eta=C_1(1+\frac{(1+M_{\beta})p}{2\lambda})$, here the $C_1$ is independent of $p$ but depends on $\Omega$, we have $C_{\eta}\leq C_2p$, where $C_2$ depends only on $M_{\beta},\Omega$ and $\lambda$ and $
M_\beta(p-1)\eta
=\frac{2\lambda M_\beta(p-1)}
{(1+M_\beta)p}
$, we obtain
		\begin{multline*}
			\frac{d}{dt}\| (w^{\frac{p}{2}})\|_{\l}^2+\frac{2\lambda (p-1)}{(1+M_{\beta})p}\int_{\Omega}|\nabla (w^{\frac{p}{2}})|^2  \di{x}\\\leq K_1 M_r\left(|\Omega|+(p-1)\|w^\frac p2\|_{\l}^2\right)\\+M_{\beta}\left(|\p\Omega|+p(p-1)C_2 \| (w^{\frac{p}{2}})\|_{\l}^2\right)+ M_v^2 \frac{p(p-1)}{2\lambda} \|w^{\frac{p}{2}}\|_{L^2(\Omega)}^2,
		\end{multline*}
        and further
        \begin{multline*}
			\frac{d}{dt}\| (w^{\frac{p}{2}})\|_{\l}^2+\frac{\lambda}{(1+M_{\beta})}\int_{\Omega}|\nabla (w^{\frac{p}{2}})|^2  \di{x}\\\leq K_1 M_r\left(|\Omega|+(p-1)\|w^\frac p2\|_{\l}^2\right)\\+M_{\beta}\left(|\p\Omega|+p(p-1)C_2 \| (w^{\frac{p}{2}})\|_{\l}^2\right)+ M_v^2 \frac{p(p-1)}{2\lambda} \|w^{\frac{p}{2}}\|_{L^2(\Omega)}^2.
		\end{multline*}
		We define $C_3:=K_1M_r|\Omega|+M_{\beta}|\p\Omega|$ and $C_4:=(K_1M_r+M_{\beta}C_2+\frac{M_v^2}{2\lambda})$, since $p-1<p$, 
		integrating from $0$ to $s$ with respect to the time variable, we obtain
		\begin{align*}
			\|w^{\frac p2}\|_{L^\infty((0,T);\l)}^2+\|\nabla (w^{\frac{p}{2}})\|_{\ll}^2&\leq C_5(C_3T+C_4p^2\|w^{\frac p2}\|_{L^2((0,T);\l)}^2+\|u_0^{\frac p2}\|_{\l}^2),
		\end{align*}
        where $C_5:=\left(1+\frac{(1+M_{\beta})}{\lambda}\right)$. 
		Let $k=1+\frac{2}{d}$, using the parabolic Gagliardo–Nirenberg-Sobolev interpolation inequality (see \cite[Chapter VI, Theorem 6.9]{lieberman1996second}) together with Young's inequality, we get
		\begin{align*}
			\|w^{\frac p2}\|_{L^{2k}((0,T)\times \Omega)}^2&\leq C_6\Big(\sup_{t\in(0,T)}\|w^{\frac p2}\|_{\l}^2+\|\nabla (w^{\frac{p}{2}})\|_{\ll}^2\Big),\\
			&\leq C_6 C_5\Big( C_3T+C_4p^2\|w^{\frac p2}\|_{L^2((0,T);\l)}^2+\|u_0^{\frac p2}\|_{\l}^2\Big).
		\end{align*}
		where $C_6$ is a positive constant depends only on $\Omega$ and the dimension $d$. Note that 
		\begin{align*}
			\|w^{\frac p2}\|_{L^{2k}((0,T)\times \Omega)}^2&=\Bigg(\int_0^T\int_\Omega w^{pk}\di{x}\di{t}\Bigg)^{\frac 1k}\\&=\|w\|_{L^{pk}((0,T);\Omega)}^p.
		\end{align*}
		Therefore,
		\begin{align*}
			\|w\|_{L^{pk}((0,T);\Omega)}^p\leq C_6C_5 \Big( C_3T+C_4p^2\|w\|_{L^p((0,T);L^p(\Omega))}^p+\|u_0\|_{L^p(\Omega)}^p\Big).
		\end{align*}
		It follows that
		\begin{align*}
			\|w\|_{L^{pk}((0,T);L^{pk}(\Omega))}\leq (C_6C_5)^{\frac 1 p} \Big( C_3T+C_4p^2\|w\|_{L^p((0,T);L^p(\Omega))}^p+\|u_0\|_{L^p(\Omega)}^p\Big)^\frac 1p.
		\end{align*}
		Let $R_p:=\max \{1,\|w\|_{L^p((0,T);L^p(\Omega))},\|u_0\|_{L^\infty (\Omega)}\}$, and $C_7$ is a $p$ independent positive constant satisfying $\max\{1,C_6C_5(C_3T+C_4+|\Omega|)\}\leq C_7$, then we have
		\begin{align*}
			\|w\|_{L^{pk}((0,T);L^{pk}(\Omega))}\leq (C_7p^2)^{\frac 1p}R_p.
		\end{align*}
		We consequently obtain
		\begin{align*}
			R_{pk}\leq (C_7p^2)^{\frac 1p}R_p.
		\end{align*}
		Let $n\in\mathbb{N}$ and set $p_n=2k^n$, this gives
		\begin{align*}
			R_{p_{(n+1)}}&\leq (C_7p_n^2)^{\frac 1{p_n}}R_{p_{n}},\\
			&\leq\Big(\prod_{j=0}^{n}(C_7p_j^2)^{\frac 1{p_j}}\Big)R_2.
		\end{align*}
		As $n\rightarrow \infty $, the sequence of positive real number $\Big(\prod_{j=0}^{n}(C_7p_j^2)^{\frac 1{p_j}}\Big)$ converges. Let \\ $C_8:=\Big(\prod_{j=0}^{\infty}(C_7p_j^2)^{\frac 1{p_j}}\Big)$, then we have 		
		\begin{align*}
			R_{p_n}&\leq C_8R_2
		\end{align*}
		for all $n\in \mathbb{N}$, we therefore obtain
		\begin{align*}
			\|w\|_{L^{\infty}((0,T)\times\Omega)}&\leq C_8R_2\\
			&=C_8 \max \{1,\|w\|_{L^2((0,T);L^2(\Omega))},\|u_0\|_{L^{\infty}(\Omega)}\}\\
            &\leq C_9 \max \{1,C_E,\|u_0\|_{L^{\infty}(\Omega)}\}.
		\end{align*}
        Here $C_9$ is chosen sufficiently large depending on $C_8$ and $T$, but independent $M$ and $\tw$.
	\end{proof}
	\begin{remark}\label{remark:uniform_bound_for_u}
		At this stage we fix the constant $M$by setting $$M_0:=\max\{C_9 \max \{1,C_E,\|u_0\|_{L^{\infty}(\Omega)}\},\sqrt{1+T}C_E\}.$$
	\end{remark}
	\begin{remark}
		The aforementioned theorem indicates that if $\widetilde{w}\in B_{M_0}$ then $P(\widetilde{w})\in B_{M_0}$. In other words, $P(\cdot)$ maps $B_M$ to itself.
	\end{remark}
	In the next theorem, we establish the continuity of the operator $P$, which is  an important ingredient for the Schauder fixed point argument.
	\begin{theorem}\label{lemma:continuity_of_P}
		Let $\widetilde{w}_n,\tw\in B_{M_0}$  and $\tw_n\rightarrow \tw$ as $n\rightarrow \infty$ with respect to $L^2$ norm, then $P(\tw_n)\rightarrow P(\tw)$.
	\end{theorem}
	\begin{proof}
		Let $P(\tw_n)=w_n$ for all $n\in\mathbb{N}$, then we have
		\begin{align}\label{eq:weak_formulation_sequence}
			\left\langle \frac{\partial w_n}{\partial t}\phi \right\rangle_{H^*,H}+\int_{\Omega}\mathbf{D}(\tw_n)\nabla w_n \nabla \phi \di{x}-\int_{\Omega}(\mathbf{v}w_n)\cdot \nabla\phi\di{x}=\int_{\Omega}f(\tw_n)\phi\di{x}+\int_{\Gamma_N}g_N(\tw_n)\phi \di{\sigma}
		\end{align}
		for all $\phi\in H$ and for all $n\in\mathbb{N}$.
		From \Cref{theorem:uniform_energy_estimates_for_linearised_problem}, we have 
		\begin{align*}
			\left\|\frac{\partial w_n}{\p t}\right\|_{{L^2((0,T);H^*)}}+\|w_n\|_{{L^\infty((0,T);L^2(\Omega))}}+\|\nabla w_n\|_{\ll}\leq C,
		\end{align*}
		where $C>0$ is independent of $n$.
		Therefore, by using Banach-Alaglou theorem  there exists a $\hat{w}\in L^2((0,T)\times \Omega)$ such that
		\begin{align*}
			\frac{\partial w_n}{\partial t}\rightarrow \frac{\partial \hat{w}}{\partial t}\qquad\mbox{weakly in}\qquad {L^2((0,T);H^*)},\\
			\nabla w_n\rightarrow \nabla \hat{w}\qquad\mbox{weakly in}\qquad {L^2((0,T);L^2(\Omega))}.
		\end{align*}
		Furthermore, by using the Aubin-Lions compactness lemma, 
		\begin{align*}
			w_n\rightarrow \hat{w} \qquad\mbox{strongly in}\qquad L^2((0,T)\times \Omega).
		\end{align*}
		To establish the continuity of $P$, we now show that $P(\tw)=\hat{w}$.
		Making use of the convergence of $ \frac{\partial w_n}{\partial t}$ and $w_n$ gives
		
		\begin{align*}              \int_0^T\left\langle\frac{\partial w_n}{\partial t}\phi \right\rangle_{H^*,H}\di{t}&\rightarrow \int_0^T\left\langle\frac{\partial \hat{w}}{\partial t}\phi \right\rangle_{H^*,H}\di{t}\\
			\int_0^T\int_\Omega (\mathbf{v}w_n)\cdot \nabla\phi\di{x}\di{t}&\rightarrow \int_0^T\int_{\Omega}(\mathbf{v}\hat{w})\cdot \nabla\phi\di{x}\di{t}
		\end{align*}
		On the diffusion term, adding and subtracting suitable terms leads to the following estimate
		\begin{align*}
			\Bigg|\int_{\Omega}&\mathbf{D}(\tw_n)\nabla w_n \nabla \phi \di{x}-\int_{\Omega}\mathbf{D}(\tw)\nabla \hat{w} \nabla \phi \di{x}\Bigg|\\
			&\leq\Bigg|\int_{\Omega}\mathbf{D}(\tw_n)\nabla w_n \nabla \phi \di{x}-\int_{\Omega}\mathbf{D}(\tw)\nabla w_n \nabla \phi \di{x}\Bigg|+\Bigg|\int_{\Omega}\mathbf{D}(\tw)\nabla w_n \nabla \phi \di{x}-\int_{\Omega}\mathbf{D}(\tw)\nabla \hat{w} \nabla \phi \di{x}\Bigg|\\
			&\leq \left| \int_{\Omega}\mathbf{D}(\tw)(\nabla w_n-\nabla \hat{w}) \nabla \phi \di{x}\right|+\int_{\Omega}|\mathbf{D}(\tw_n)-\mathbf{D}(\tw)||\nabla w_n| |\nabla \phi| \di{x}
		\end{align*}
		We have $\nabla w_n$ weakly converges to $ \nabla \hat{w}_n$, therefore, the first term of the right-hand side converges to $0$ as $n\rightarrow \infty$. In addition, since we assumed $\tw_n\rightarrow \widetilde{w}$ strongly in $L^2((0,T)\times\Omega)$, and using the structure \eqref{eq:D(u)}, the second term of the right-hand side also converges to $0$ as $n\rightarrow \infty$. Consequently as $n\rightarrow \infty$, we get 
		\begin{align*}
			\int_0^T\int_{\Omega}\mathbf{D}(\tw_n)\nabla w_n \nabla \phi \di{x}\di{t}\rightarrow \int_0^T\int_{\Omega}\mathbf{D}(\tw)\nabla \hat{w} \nabla \phi \di{x}\di{t}.
		\end{align*}
		To find the limit of the reaction term, observe that
		\begin{align*}
			\frac{\p}{\p u}f(u)=r(x)\frac{K(x)^2}{(K(x)+u)^2}-d(x)\frac{K_D(x)^2}{(K_D(x)+u)^2}.
		\end{align*}
		In particular
		\begin{align}
			\left|\frac{\p}{\p u}f(u)\right|&\leq|r(x)|+|d(x)|\nonumber\\
			&\leq C.\label{eq:derivative_of_f}
		\end{align}
		As a result, $f$ is Lipschitz continuous on the range of $u$. Thus together with the assumption  $\tw_n\rightarrow \tw$, we have
		\begin{align*}
			\int_0^T\int_{\Omega}f(\tw_n)\phi\di{x}\di{t}\rightarrow \int_0^T\int_{\Omega}f(\tw)\phi\di{x}\di{t}.
		\end{align*}
		We proceed to show the convergence of the boundary term. 
        From the trace theorem, we have 
        \begin{align*}
            \|\tw_n-\tw\|_{L^2(\Gamma_N)}^2\leq C \|\tw_n-\tw\|_{L^2(\Omega)}\|\tw_n-\tw\|_{H^1(\Omega)}.
        \end{align*}
        Integrating from $0$ to $T$, and using Cauchy-Schwrz inequality, we get 
        \begin{align*}
            \|\tw_n-\tw\|_{L^2(0,T;L^2(\Gamma_N))}^2&\leq C \|\tw_n-\tw\|_{L^2(0,T;L^2(\Omega))}\|\tw_n-\tw\|_{L^2(0,T;H^1(\Omega))}\\
            &\leq C\|\tw_n-\tw\|_{L^2(0,T;L^2(\Omega))}.
        \end{align*}
        Since $\tw_n\rightarrow \tw$\ strongly in $L^2((0,T)\times \Omega)$, it follows that $\tw_n\rightarrow \tw$\ strongly in $L^2((0,T);L^2 (\Gamma_N))$.
        Using the Lipschitz continuity property of the function $g$ and the trace inequality result in
		\begin{align*}      \Bigg|\int_0^T\int_{\Gamma_N}g_N(\tw_n)\phi \di{\sigma}\di{t}-\int_0^T\int_{\Gamma_N}g_N(\tw)\phi \di{\sigma}\di{t}\Bigg|&\leq C\int_0^T\int_{\Gamma_N}|\tw_n-\tw||\phi|\di{\sigma}\di{t}\\
        &\leq C\|\tw_n-\tw\|_{L^2(0,T;L^2(\Gamma_N))}\|\phi\|_{L^2(0,T;L^2(\Gamma_N))}.
		\end{align*}
		Since $\tw_n$ converges to $\tw$ in $L^2((0,T);L^2 (\Gamma_N))$ yields
		\begin{align*}
			\int_0^T\int_{\Gamma_N}g_N(\tw_n)\phi \di{\sigma}\di{t}\rightarrow\int_0^T\int_{\Gamma_N}g_N(\tw)\phi \di{\sigma}\di{t}\qquad{ as } \quad n\rightarrow \infty.
		\end{align*}
		Finally, collecting all the convergence results mentioned above and using them on \eqref{eq:weak_formulation_sequence}, allows us to conclude 
		\begin{multline*}
			\int_0^T\int_{\Omega}\frac{\partial \hat{w}}{\partial t}\phi \di{x}\di{t}+\int_0^T\int_{\Omega}\mathbf{D}(\tw)\nabla \hat{w} \nabla \phi \di{x}\di{t}-\int_0^T\int_{\Omega}(\mathbf{v}\hat{w})\cdot \nabla\phi\di{x}\di{t}\\
=\int_0^T\int_{\Omega}f(\tw)\phi\di{x}+\int_0^T\int_{\Gamma_N}g_N(\tw)\phi \di{\sigma}\di{t}.
		\end{multline*}
		Therefore, we get $P(\tw)=\lim_{n\rightarrow \infty}P(\tw_n)$.
	\end{proof}
	Building upon the analysis of the auxiliary problem, we now establish the existence of the weak solution to our microscopic model.
	
	\begin{theorem}[Existence]\label{theorem:existence}
		There exists a non-negative globally bounded function \\ $u\in L^2((0,T);H^1(\Omega))\cap H^1((0,T);H^*(\Omega))\cap B_{M_0}$, such that $u$ is the weak solution of the problem \eqref{eq:microscopic-model} in the  sense of the Definition \ref{def:weak_formulation}.
	\end{theorem}
	\begin{proof}
		We show the existence of the weak solution by using the Schauder fixed point theorem. By definition, $B_{M_0}$ is a non-empty, closed convex set of the Banach space $L^2((0,T)\times\Omega)$. From \cref{lemma:continuity_of_P}, we have $P:B_{M_0}\rightarrow L^2((0,T)\times \Omega)$ is continuous map and using \cref{lemma:positivity} and \cref{lemma:uniform_bound}, we get $P(B_{M_0})\subset B_{M_0}$. Moreover, using the Aubin-Lions compactness lemma, $L^2((0,T);H^1(\Omega))\cap H^1((0,T);H^1(\Omega)^*)$ is compactly embedded in $L^2((0,T);L^2(\Omega))$  and from the \Cref{theorem:uniform_energy_estimates_for_linearised_problem}, $P(B_{M_0})$ is a closed bounded subset of $L^2((0,T);H^1(\Omega))\cap H^1((0,T);H^1(\Omega)^*)$, therefore we get that $P(B_{M_0})$ is compactly embedded in $L^2((0,T);L^2(\Omega))$. Finally, by the Schauder fixed point theorem, we obtain that there exists a fixed point $u\in B_{M_0}\cap L^2((0,T);H)\cap H^1((0,T);H^*)$ such that $P(u)=u$.
	\end{proof}
	
	\subsection{Weak-strong uniquness}
	We now turn our attention to study the uniqueness of the solution to our microscopic model. Note that the existence argument based on the Schauder fixed point theorem does not guarantee the uniqueness. Moreover, because of the strong nonlinear structure of the diffusion tensor, the standard energy method is not suitable to prove the uniqueness of weak solutions. We therefore establish weak-strong uniqueness: whenever a solution has additional regularity, any weak solution with the same initial data must coincide with it.
	\begin{theorem}[Weak-strong uniquness]\label{theorem:weak_strong_uniquness}
		Let  $u$ and $v$ be two weak solutions for the problem \eqref{eq:microscopic-model} in the sense of \cref{def:weak_formulation}. Suppose the solutions $u$ have the additional regularity $u\in L^q((0,T);W^{1,p}(\Omega))$ with $p>\max\{2,d\}$ and $q\geq \frac{2p}{p-d}$ then $u=v$ almost everywhere in $(0,T)\times \Omega$.
	\end{theorem}
	
	\begin{proof}
		Set $w:=v-u$. Consider the weak formulation of $u$ and $v$ with the same test function, and  subtracting the weak formulations, we obtain
		\begin{multline*}
			\left\langle \frac{\partial w}{\partial t},\phi\right\rangle_{H^*,H}+\int_{\Omega}\left(\mathbf{D}(v)\nabla v-\mathbf{D}(u)\nabla u\right)\cdot \nabla \phi \di{x}-\int_{\Omega}(\mathbf{v}w) \nabla\phi\di{x}\\
			=\int_{\Omega}\left(f(v)-f(u)\right)\phi\di{x}+\int_{\Gamma_N}\left(g_N(v)-g_N(u)\right)\phi \di{\sigma}
		\end{multline*}
		for all $\phi\in H$ and a.e. $t\in (0,T)$ with $w(0)=0$.
		Choosing the test function $\phi=w$, and adding and subtracting suitable terms, we get 
		\begin{multline*}
			\left\langle \frac{\partial w}{\partial t},w\right\rangle_{H^*,H}+\int_{\Omega}\mathbf{D}(v)\nabla w\cdot\nabla w \di{x}\\
			=-\int_\Omega\left(\mathbf{D}(v)-\mathbf{D}(u)\right)\nabla u\cdot \nabla w \di{x}+\int_{\Omega}(\mathbf{v}w) \nabla w\di{x}\\
            +\int_{\Omega}\left(f(v)-f(u)\right)w\di{x}+\int_{\Gamma_N}\left(g_N(v)-g_N(u)\right)w \di{\sigma}.
		\end{multline*}
		From the structure \eqref{eq:D(u)}, and \eqref{eq:derivative_of_f}, we get $\mathbf{D}(\cdot)$ and $f(\cdot)$ are Lipchitz continuous, and from the definition of $g_N$, $g_N$ is Lipchitz continuous, in addition using \Cref{lemma:ellipticity_condition_for_D}, we get 
		\begin{multline*}
			\frac12\frac{d}{dt}\int_\Omega w^2\di{x}+\lambda \int_{\Omega}|\nabla w|^2 \di{x}
			\\
            \leq C\int_\Omega| w||\nabla u|| \nabla w |\di{x}+M_v\|w\|_{\l}\|\nabla w\|_{\l}+C\int_{\Omega}w^2\di{x}+C\int_{\Gamma_N}w^2 \di{\sigma}.
		\end{multline*}
		Set $r=\frac{2p}{p-2}$, then $\frac{1}{r}+\frac1p+\frac12=1$. Therefore, using the generalized Hölder inequality gives
		\begin{align*}
			\int_\Omega| w||\nabla u|| \nabla w |\di{x}\leq \|w\|_{L^r(\Omega)}\|\nabla u\|_{L^p(\Omega)}\|\nabla w\|_{L^2(\Omega)}.
		\end{align*}    
		Since we assumed $p>\max\{2,d\},$ using the Gagliardo–Nirenberg interpolation inequality leads to
		\begin{align*}
			\|w\|_{L^r(\Omega)}\leq C\|w\|_{L^2(\Omega)}^{1-\theta}\|\nabla w\|_{L^2(\Omega)}^{\theta},
		\end{align*}
		where $\theta:=d\left(\frac12-\frac1r\right)$, by plugging the definition of $r$, we get $\theta=\frac dp$. 
		\begin{align*}
			\int_\Omega| w||\nabla u|| \nabla w |\di{x}\leq C \|w\|_{L^2(\Omega)}^{1-\frac dp}\|\nabla u\|_{L^p(\Omega)}\|\nabla w\|_{L^2(\Omega)}^{1+\frac dp}.
		\end{align*}
		By applying Young's inequality with conjugate exponents $\frac{2p}{p-d}$ and $\frac{2p}{p+d}$ yields
		\begin{align*}
			\int_\Omega| w||\nabla u|| \nabla w |\di{x}\leq \eta \|\nabla w\|_{L^2(\Omega)}^2+C_\eta\|\nabla u\|_{L^p(\Omega)}^{\frac{2p}{p-d}}\|w\|_{L^2(\Omega)}^2.
		\end{align*}
		Since $\Omega$ is a bounded domain with a Lipschitz boundary, using the trace inequality and Young's inequality, we have
		\begin{align*}
			\|w\|_{L^2(\partial \Omega)}^2&\leq C \|w\|_{L^2( \Omega)} \|\nabla w\|_{L^2( \Omega)}\\
			&\leq \eta \|\nabla w\|_{L^2( \Omega)}^2+C_\eta \|w\|_{L^2( \Omega)}^2.
		\end{align*}
        Again using Young's inequality,
        Using Young's inequality,
        \begin{align*}
            M_v\|w\|_{\l}\|\nabla w\|_{\l}
\leq \eta\|\nabla w\|_{\l}^2 +C_{\eta} M_v^2\|w\|_{\l}^2.
        \end{align*}

		Now, choosing $\eta$ small enough, we get
		\begin{align*}
			\frac12\frac{d}{dt}\int_\Omega w^2\di{x}+\frac\lambda 2 \int_{\Omega}|\nabla w|^2 \di{x}
			\leq C \left(1+\|\nabla u\|_{L^p(\Omega)}^{\frac{2p}{p-d}}\right)\|w\|_{L^2( \Omega)}^2.
		\end{align*}
		And therefore,
		\begin{align*}
			\frac12\frac{d}{dt}\int_\Omega w^2\di{x}
			\leq C \left(1+\|\nabla u\|_{L^p(\Omega)}^{\frac{2p}{p-d}}\right)\|w\|_{L^2( \Omega)}^2.
		\end{align*}
		
		We have $u\in L^q((0,T);W^{1,p}(\Omega))$ with $q\geq \frac{2p}{p-d},$ that gives $\int_0^t\left(1+\|\nabla u\|_{L^p(\Omega)}^{\frac{2p}{p-d}}\right)\di{t}\leq C.$ Finally, from the Grönwall's inequality we obtain $w\equiv 0$, a.e. $(t,x)\in (0,T)\times \Omega$.
	\end{proof}
	\section{Uniform energy estimates and homogenization}
	In this section, we derive the effective model for the microscopic equation. 
	\begin{lemma}\label{theorem:uniform_energy_estimates}
		The weak solution $u^\es$ satisfies the following uniform energy bound
		\begin{align}\label{eq:uniform_energy_estimates}
			\left\|\frac{\partial u^\es}{\p t}\right\|_{{L^2((0,T);H^*)}}+\|u^\es\|_{{L^\infty((0,T)\times (\Omega))}}+\|\nabla u^\es\|_{\ll}\leq C,
		\end{align}
		where $C$ is a constant independent of $\es$.
	\end{lemma}
	
	\begin{proof}
		From \Cref{lemma:ellipticity_condition_for_D} and \Cref{theorem:existence}, we know $u^\es$ is globally bounded and $\mathbf{D}^\es(u)$ is uniformly positive definite and globally bounded. Now in the weak formulation \eqref{def:weak_formulation}, choosing $\phi=u^\es$ and following the similar lines of the proof of \Cref{theorem:uniform_energy_estimates_for_linearised_problem}, we obtain \eqref{eq:uniform_energy_estimates}.
		
	\end{proof}
	\begin{definition}[Two-scale convergence]
		A sequence of functions $v^\es\in\ll$ is said  to two-scale converge to a limit $v^0\in L^2((0,T)\times \Omega\times Y)$, if for any $\phi\in L^2((0,T)\times\Omega; C_{\sharp}(\bar Y))$ the following holds:
		\begin{align*}
			\lim_{\es\rightarrow 0}\intqt v^\es(t,x)\phi(t,x,\frac x\es)\dxdt=\intqt \int_Y v^0 (t,x,y)\phi(t,x,y)\di{y}\dxdt.
		\end{align*}
		In addition, if we have 
		\begin{align*}
			\|v^\es\|_{\ll}\rightarrow \|v^0\|_{L^2((0,T)\times\Omega\times Y)}
		\end{align*}
		then we say that $v^\es$ strongly two-scale converges to $v^0$.
	\end{definition}
	\begin{theorem}\label{theorem:two-scale_convergence}
		There exists a $u^0\in L^2((0,T);H)\cap H^1((0,T);H^*)$ and a $u^1\in L^2((0,T)\times \Omega;H_{\#}^1(Y)/\mathbb{R}) $ such that upto a subsequnce, as $\es\to 0,$
		\begin{subequations}
			\begin{align}
				u^\es(t,x)&\overset{2}{\rightharpoonup} u^0(t,{x})\label{eq:two-scale_convergence_for_u}\\
				\nabla u^\es(t,x)&\overset{2}{\rightharpoonup} \nabla u^0(t,x)+\nabla_y u^1(t,x,y)\label{eq:two-scale_convergence_for_gradient_term} \\
				\dfrac{\partial u^\es(t,x)}{\partial t}&\longrightarrow  \dfrac{\partial u^0(t,x)}{\partial t} \qquad\text{weakly in }L^2(0,T;H^*)\label{eq:convergence_for_time_derivative_term}
			\end{align}
		\end{subequations}
		where the first two convergences are in the sense of two-scale convergence. Moreover, 
        \begin{align*}
            u^\es&\longrightarrow u^0 \qquad\text{strongly in }L^2(0,T\times \Omega)\\
            u^\es|_{\Gamma_N}&\longrightarrow u^0|_{\Gamma_N} \qquad\text{strongly in }L^2((0,T);L^2(\Gamma_N))
        \end{align*}
        and,
        \begin{align*}
            \mathbf{D}\left(u^\es,\frac{x}{\es}\right) \longrightarrow \mathbf{D}\left(u^0,y\right)
        \end{align*}  
        in the sense of strong two-scale convergence.
	\end{theorem}
	\begin{proof}
		The proof of \eqref{eq:two-scale_convergence_for_gradient_term}--\eqref{eq:convergence_for_time_derivative_term} follows from the \Cref{theorem:uniform_energy_estimates} and the two-scale compactness lemma (see \cite{Allaire1992}). Again using the \Cref{theorem:uniform_energy_estimates} and the Aubin-Lions compactness lemma, we obtain strong convergence of $u^\es$ to $u^0$ with respect to $L^2$ norm. From the trace inequality, we have 
		\begin{align*}
			\|u^\es-u^0\|_{L^2((0,T);L^2(\Gamma_N))}^2\leq C \|u^\es-u^0\|_{\ll}\|\nabla (u^\es-u^0)\|_{\ll}.
		\end{align*}
		Since the first term on the right side converges to $0$ as $\es \rightarrow 0$ and the second term is uniformly bounded with respect to $\es$, we get  $u^\es|_{\Gamma_N}$ converges to $u^0|_{\Gamma_N}$ strongly in $L^2((0,T);L^2(\Gamma_N))$.
		It remains to show that $\mathbf{D}\left(u^\es,\frac{x}{\es}\right)$ strongly two-scale converges to $\mathbf{D}\left(u^0,y\right)$. For that, we first show $\mathbf{D}\left(u^\es,\frac{x}{\es}\right)$ two-scale converges to $\mathbf{D}\left(u^0,y\right)$. Let $\phi \in L^2((0,T)\times\Omega; C_{\sharp}(\bar Y))$, we have
		
		\begin{multline*}
			\lim_{\es\rightarrow 0}\intqt\mathbf{D}\left(u^\es,\frac{x}{\es}\right)\phi(t,x,\frac x\es)\dxdt=\lim_{\es\rightarrow 0}\intqt\left(\mathbf{D}\left(u^\es,\frac{x}{\es}\right)-\mathbf{D}\left(u^0,\frac{x}{\es}\right)\right)\phi(t,x,\frac x\es)\dxdt\\
			+  \lim_{\es\rightarrow 0}\intqt\mathbf{D}\left(u^0,\frac{x}{\es}\right)\phi(t,x,\frac x\es)\dxdt.
		\end{multline*}
		Since $\mathbf{D}\left(\cdot,y\right)$ is Lipschitz continuous and $u^\es$ strongly converges to $u^0$ with respect to the $L^2$ norm, the first term on the right-hand side converges to $0$. Using the oscillation lemma (see \cite[Lemma 1.3]{Allaire1992}), the second term converges to $\intqt\int_Y\mathbf{D}\left(u^0,y\right)\phi(t,x,y)\di{y}\dxdt$. Therefore, $\mathbf{D}\left(u^\es,\frac{x}{\es}\right)\rightarrow\mathbf{D}\left(u^0,y\right)$ in the two-scale convergence sense.
		We have 
		\begin{multline*}
			\left|\left\|\mathbf{D}\left(u^\es,\frac{x}{\es}\right)\right\|_{\ll}-\left\|\mathbf{D}\left(u^0,y\right)\right\|_{L^2((0,T)\times\Omega\times Y)}\right|\\
			\leq \left|\left\|\mathbf{D}\left(u^\es,\frac{x}{\es}\right)\right\|_{\ll}-\left\|\mathbf{D}\left(u^0,\frac{x}{\es}\right)\right\|_{\ll}\right|\\
			+\left|\left\|\mathbf{D}\left(u^0,\frac{x}{\es}\right)\right\|_{\ll}-\left\|\mathbf{D}\left(u^0,y\right)\right\|_{L^2((0,T)\times\Omega\times Y)}\right|\\
			\leq \left\|\mathbf{D}\left(u^\es,\frac{x}{\es}\right)-\mathbf{D}\left(u^0,\frac{x}{\es}\right)\right\|_{\ll}\\
    +\left|\left\|\mathbf{D}\left(u^0,\frac{x}{\es}\right)\right\|_{\ll}-\left\|\mathbf{D}\left(u^0,y\right)\right\|_{L^2((0,T)\times\Omega\times Y)}\right|.
		\end{multline*}
		Using the Lipschitz continuity of  $\mathbf{D}\left(\cdot,y\right)$ together with the strong convergence of $u^\es$  to $u^0$, it follows that the first term on the right-hand side converges to $0$ as $\es\rightarrow 0$. As a direct application of the oscillation lemma \cite[Lemma 1.3]{Allaire1992}, as $\es\rightarrow 0, $ the second term also vanishes. Thus, we get the strong two-scale convergence of $\mathbf{D}\left(u^\es,\frac{x}{\es}\right)$ to $\mathbf{D}\left(u^0,y\right)$.
	\end{proof}

	\begin{theorem}\label{thm_homogenization}
		As $\es\rightarrow 0,$ upto a subsequence the microscopic solution $u^\es$ converges to $u^0$ strongly in $\ll$, where $u^0$ is the weak solution of the effective model
		\begin{subequations}\label{eq:effective_model}
			\begin{align}
				\frac{\partial u^0}{\partial t} 
				- \nabla \cdot \left( \mathbf{D}_{\text{eff}}(u^0) \nabla u^0 \right)
				+ \nabla \cdot \left( \mathbf{v}_{\text{eff}} u^0 \right)
				&= f(u^0, x), && \mbox{in}\quad (0,T)\times \Omega, \\
				u^0(x,t) &= g_D, && \mbox{on}\quad (0,T)\times \Gamma_D, \\
				\mathbf{n} \cdot \left( -\mathbf{D}_{\text{eff}}(u^0) \nabla u^0 
				+ \mathbf{v}_{\text{eff}} u^0 \right)
				&=- g_N(u^0, x), &&  \mbox{on}\quad (0,T)\times \Gamma_N, \\
				u^0(x,t_0) &= u_0(x), && \mbox{in}\quad  \Omega,. 
			\end{align}
			with the effective coefficients
			\begin{align}
				[\mathbf{D}_{\text{eff}}]_{i,j}(u^0)&:=\int_Y \mathbf{D}(u^0,y)(\nabla_y w_j+e_j)\cdot e_i\di{y}\label{eq:effective_diffusion}\\
				\mathbf{v}_{\text{eff}}&:=\int_Y \mathbf{v}(y)\di{y}\label{eq:effective_drift}.
			\end{align}
			where $i,j\in\{1,\cdots,d\}$ and $w_i\in H_{\sharp}(Y)/ \mathbb{R}$ is the unique weak solution of the cell problem
			\begin{align*}
				-\nabla_y \cdot (\mathbf{A}(y)\nabla_y w_i)&=\nabla_y \cdot (\mathbf{A}(y) e_i) \qquad\mbox{in} \qquad Y\\
				\int_Yw\di{y}&=0\\
				w_i(t,x,\cdot)&\text{ is Y- periodic}.
			\end{align*}
			where $\mathbf{A}(y):=D_{\parallel}(y)
e_{\parallel}(y)\otimes e_{\parallel}(y)
+
D_{\perp}(y)
\sum_{i=1}^{d-1}
e_{\perp,i}(y)\otimes e_{\perp,i}(y).$
			
		\end{subequations}
	\end{theorem}
	\begin{proof}
		To derive the effective model, we first choose the test function $\phi=\phi_0(t,x)\in C_c^\infty((0,T)\times \overline \Omega)$ in the weak formulation \eqref{def:weak_formulation}, we get
		\begin{multline*}
			\int_0^T \left\langle \frac{\partial u^\es}{\partial t},\phi_0\right\rangle_{H^*,H}\di{t}+\int_0^T\int_{\Omega}\mathbf{D}(u^\es)\nabla u^\es \nabla \phi_0 \dxdt-\int_0^T\int_{\Omega}(\mathbf{v}u^\es) \nabla\phi_0\dxdt\\
			=\int_0^T\int_{\Omega}f(u^\es)\phi_0\dxdt+\int_0^T\int_{\Gamma_N}g_N(u^\es)\phi_0 \di{\sigma}\di{t}.
		\end{multline*}
		Using \Cref{theorem:two-scale_convergence} and Lipschitz continuity property of $f(\cdot)$ and $g_N(\cdot)$, as $\es \rightarrow 0$, we obtain
		\begin{multline}\label{eq:phi0_limit}
			\int_0^T\left\langle \frac{\partial u^0}{\partial t},\phi_0\right\rangle_{H^*,H}\di{t}+\int_0^T\int_{\Omega}\int_Y\mathbf{D}(u^0,y)(\nabla u^0+\nabla_y u^1) \nabla \phi_0 \dxdt-\int_0^T\int_{\Omega}\int_Y(\mathbf{v}(y)u^0) \nabla\phi_0\dxdt\\
			=\int_0^T\int_{\Omega}f(u^0)\phi_0\dxdt+\int_0^T\int_{\Gamma_N}g_N(u^0)\phi_0 \di{\sigma}\di{t}.
		\end{multline}
		To write $u^1$ in terms of $u^0$ and a suitable cell problem, we choose the test function $\phi=\es\phi_1$ in the weak formulation \eqref{def:weak_formulation}, where $\phi_1(t,x,\frac{x}{\es})\in
 C_c^\infty
((0,T)\times\Omega;C_\#^\infty(Y))
 $ and we obtain
		\begin{multline*}
			\es\int_0^T \left\langle \frac{\partial u^\es}{\partial t},\phi_1\right\rangle_{H^*,H}\di{t}+\es\int_0^T\int_{\Omega}\mathbf{D}(u^\es)\nabla u^\es (\nabla_x \phi_1+\frac{1}{\es}\nabla_y \phi_1) \dxdt\\
			-\es\int_0^T\int_{\Omega}(\mathbf{v}u^\es) (\nabla_x \phi_1+\frac{1}{\es}\nabla_y \phi_1)\dxdt
			=\es\int_0^T\int_{\Omega}f(u^\es)\phi_1\di{x}\dxdt+\es\int_0^T\int_{\Gamma_N}g_N(u^\es)\phi_0 \di{\sigma}\di{t}.
		\end{multline*}
		Taking the limit $\es\rightarrow 0$ leads to
		\begin{align*}
			\intqty \mathbf{D}(u^0,y)(\nabla_x u^0+\nabla_y u^1)\nabla_y \phi_1(t,x,y)\dydt-\intqty (\mathbf{v}(y)u^0) \nabla_y\phi_1\dydt=0.
		\end{align*}
		Since $\mathbf{v}$ is divergence free, we get
		\begin{align*}
			\intqty \mathbf{D}(u^0,y)\nabla_y u^1\nabla_y \phi_1(t,x,y)\dydt= - \intqty \mathbf{D}(u^0,y)\nabla_x u^0\nabla_y \phi_1(t,x,y)\dydt.
		\end{align*}
		The structure of the aforementioned problem allows us to write $u^1=\nabla u^0(t,x)\cdot W(t,x,y)$, where $W:=(w_1,\cdots,w_d)$ such that, for any fixed $(t,x)\in (0,T)\times\Omega$,  $w_i(t,x,\cdot)\in H_{\sharp}(Y)/ \mathbb{R}$ solves the cell problem \begin{align}\label{eq:cell_problem}
			\int_Y \mathbf{D}(u^0,y)\nabla_y w_i\nabla_y \psi(y)\di{y}=- \int_Y \mathbf{D}(u^0,y)e_i\nabla_y \psi(y)\di{y}.
		\end{align}
		From the definition of $\mathbf{D}_{\text{eff}}$, we have 
		\begin{align*}
			\int_Y \mathbf{D}(u^0,y) (\nabla_x u^0+\nabla_y u^1)\di{y}= \mathbf{D}_{\text{eff}}(u^0)\nabla_x u^0.
		\end{align*}
		Thus, the identity \eqref{eq:phi0_limit} simplifies to
		\begin{multline*}
			\int_0^T\left\langle \frac{\partial u^0}{\partial t},\phi_0\right\rangle_{H^*,H}\di{t}+\int_0^T\int_{\Omega}\mathbf{D}_{\text{eff}}(u^0)\nabla u^0 \nabla \phi_0 \dxdt-\int_0^T\int_{\Omega}(\mathbf{v}_{\text{eff}}u^0) \nabla\phi_0\dxdt\\
			=\int_0^T\int_{\Omega}f(u^0)\phi_0\dxdt++\int_0^T\int_{\Gamma_N}g_N(u^0)\phi_0 \di{\sigma}\di{t},
		\end{multline*}
		which is the weak formulation of the system \eqref{eq:effective_model}. Finally, choosing the test function $\phi_0\in C^\infty([0,T]\times \overline \Omega)$ with $\phi_0(T)=0$ in the weak formulation yields $u^0(0)=u_0.$
	\end{proof}
	\begin{remark}
		Since the effective model has a nonlinear diffusion coefficient, the standard uniqueness arguments are not directly applicable. However, we can show weak-strong uniqueness for the effective model in the same way as in \Cref{theorem:weak_strong_uniquness}.
	\end{remark}

\section{Numerical results}

In this part, we consider the fully discrete finite element method to compute the approximate solutions of both microscopic and macroscopic models presented in the paper. We also present numerical studies to show the effectiveness of the model with real applications. In particular, the numerical experiments are divided into two parts. In Part I, we examine the accuracy of the homogenized theory proved in Theorem~\ref{thm_homogenization} in the earlier parts of the paper; then in Part II, we consider the examples of using the models to study intracellular vesicle transport.

\subsection{Part I}

In this subsection, we present three numerical examples. In Example 1, we illustrate the difficulty of computing the microscopic solution when the variable $\es$ is smaller than the mesh size $h$. In the second example, we verify that the microscopic solution converges to the solution of the effective model and find its accuracy.

In both examples, we take $\Omega=(0,1)^3$, $T=0.02$, $
\Gamma_D=\{x\in\partial\Omega:x_1=0\},$ and $\Gamma_N=\partial\Omega\setminus\Gamma_D.$
The nonlinear diffusion tensor and the microscopic velocity are
\begin{align*}
\mathbf D^\varepsilon(u,x)=(1+0.6|u|)\mathbf A\left(\frac{x}{\varepsilon}\right),\qquad
\mathbf v^\varepsilon(x)=0.03
\begin{pmatrix}
	\sin(2\pi x_2/\varepsilon)\\
	\sin(2\pi x_3/\varepsilon)\\
	\sin(2\pi x_1/\varepsilon)
\end{pmatrix},
\end{align*}
where
\begin{align*}
\mathbf A(y)=\operatorname{diag}\left(
\frac{0.2}{1+\gamma\cos(2\pi y_1)},
\frac{0.01}{1+\gamma\cos(2\pi y_2)},
\frac{0.01}{1+\gamma\cos(2\pi y_3)}
\right),\qquad \gamma=0.95.
\end{align*}
Notice that $\nabla\cdot\mathbf v^\varepsilon=0$ and that the average of $\mathbf v^\varepsilon$ over the periodic cell is zero. The nonlinear reaction and boundary flux are
\begin{align*}
f(u,x)=0.8\frac{u}{1+u/2}-0.4\frac{u}{1+u},\qquad
g_N(u,x)=\beta(x)\frac{u}{1+u},
\end{align*}
where $\beta(x)=0.1$ on the face $x_1=1$ and $\beta(x)=0$ on the remaining part of $\Gamma_N$.

For both examples, we use the same family of manufactured solutions:
\begin{equation}
	\label{eq:manufactured-family}
	u_{\mathrm{ex}}^0(x,t)=0.5+0.16e^{-t}\prod_{j=1}^3\sin^2(\pi x_j),
	\qquad
	u_{\mathrm{ex}}^\varepsilon(x,t)=u_{\mathrm{ex}}^0(x,t)
	+\frac{\gamma\varepsilon}{2\pi}\sum_{j=1}^3
	\sin\left(\frac{2\pi x_j}{\varepsilon}\right)
	\frac{\partial u_{\mathrm{ex}}^0}{\partial x_j}(x,t).
\end{equation}
Consequently, $u_{\mathrm{ex}}^\varepsilon\to u_{\mathrm{ex}}^0$ as $\varepsilon\to0$. On $\Gamma_D$, the corresponding Dirichlet condition is $g_D=0.5$.

\subsubsection*{Example 1: Loss of microscopic resolution on a fixed mesh}

To demonstrate the problematic loss of accuracy for the microscopic model, we consider the following manufactured volume source and Neumann correction are defined by
\begin{align*}
s_{\mathrm{MMS}}^\varepsilon=
\frac{\partial u_{\mathrm{ex}}^\varepsilon}{\partial t}
-\nabla\cdot\left(\mathbf D^\varepsilon(u_{\mathrm{ex}}^\varepsilon,x)
\nabla u_{\mathrm{ex}}^\varepsilon\right)
+\nabla\cdot\left(\mathbf v^\varepsilon u_{\mathrm{ex}}^\varepsilon\right)
-f(u_{\mathrm{ex}}^\varepsilon,x),
\end{align*}
and
\begin{align*}
\eta_{\mathrm{MMS}}^\varepsilon=
\mathbf n\cdot\left(
\mathbf D^\varepsilon(u_{\mathrm{ex}}^\varepsilon,x)
\nabla u_{\mathrm{ex}}^\varepsilon
-\mathbf v^\varepsilon u_{\mathrm{ex}}^\varepsilon
\right)-g_N(u_{\mathrm{ex}}^\varepsilon,x).
\end{align*}
The manufactured solution satisfies the microscopic problem with the volume term $f(u^\varepsilon,x)+s_{\mathrm{MMS}}^\varepsilon$ and the boundary flux $g_N(u^\varepsilon,x)+\eta_{\mathrm{MMS}}^\varepsilon$.

To approximate the solution of \ref{eq:microscopic-model}, we consider the continuous piecewise linear finite element method for the spatial discretization, while a semi-implicit strategy is used for the time iteration. First, let $\mathcal T_h$ be a conforming tetrahedral mesh of $\Omega$ with the mesh size $0<h<1$ and define
\[
V_h=\{v_h\in C(\overline\Omega):v_h|_K\in\mathbb P_1(K),\ K\in\mathcal T_h\},\quad
V_{h,0}=\{v_h\in V_h:v_h=0\text{ on }\Gamma_D\},
\]
and $V_{h,g}^n=\{v_h\in V_h:v_h=I_hg_D(\cdot,t_n)\text{ on }\Gamma_D\}$. Here, $\mathbb{P}_1$ is the set of piecewise polynomials with degree at most $1$. We split the reaction term as
\[
f(u,x)=P(u,x)-L(u,x)u,\qquad
P(u,x)=0.8\frac{u}{1+u/2},\qquad L(u,x)=\frac{0.4}{1+u}.
\]

\medskip
\noindent\textbf{Algorithm 1 (Semi-implicit FEM for the microscopic problem).}
Find $U_h^{\varepsilon,n+1}\in V_{h,g}^{n+1}$ such that, for every $\varphi_h\in V_{h,0}$,
\begin{equation}
	\label{eq:algorithm-microscopic}
	\begin{aligned}
		\left(\frac{U_h^{\varepsilon,n+1}-U_h^{\varepsilon,n}}{\tau},\varphi_h\right)
		&+\left(\mathbf D^\varepsilon(U_h^{\varepsilon,n},x)
		\nabla U_h^{\varepsilon,n+1},\nabla\varphi_h\right)
		-\left(\mathbf v^\varepsilon U_h^{\varepsilon,n+1},\nabla\varphi_h\right) +\left(L(U_h^{\varepsilon,n},x)U_h^{\varepsilon,n+1},\varphi_h\right)
		\\
		&=\left(P(U_h^{\varepsilon,n},x),\varphi_h\right)
		+\left(s_{\mathrm{MMS}}^\varepsilon(\cdot,t_n),\varphi_h\right) +\left\langle
		g_N(U_h^{\varepsilon,n},x)+\eta_{\mathrm{MMS}}^\varepsilon(\cdot,t_n),
		\varphi_h\right\rangle_{\Gamma_N}.
	\end{aligned}
\end{equation}

We use a fixed uniform mesh with $h=1/20$, the time-step size $\tau=5\times10^{-4}$, and $\varepsilon\in\left\{\frac1{32},\frac1{64}\right\}.$

\begin{figure}[!htbp]
	\centering
	\begin{subfigure}[t]{0.98\textwidth}
		\centering
		\includegraphics[width=\linewidth]{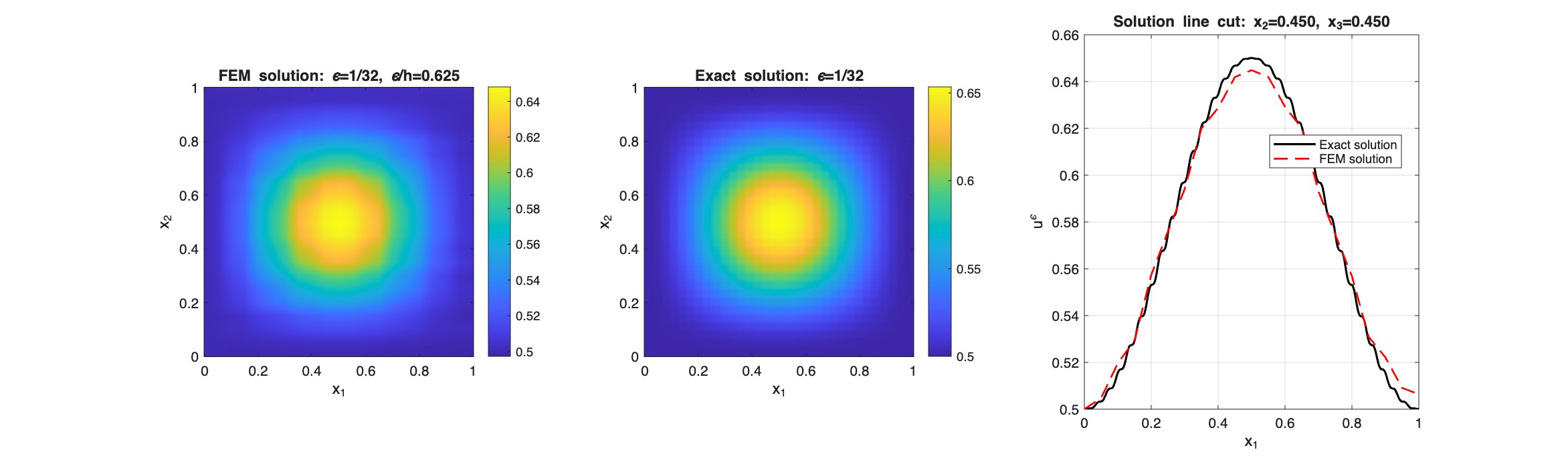}
		\caption{$\varepsilon=1/32$, for which $\varepsilon/h=0.625$.}
		\label{fig:example1-eps32}
	\end{subfigure}
	
	\medskip
	
	\begin{subfigure}[t]{0.98\textwidth}
		\centering
		\includegraphics[width=\linewidth]{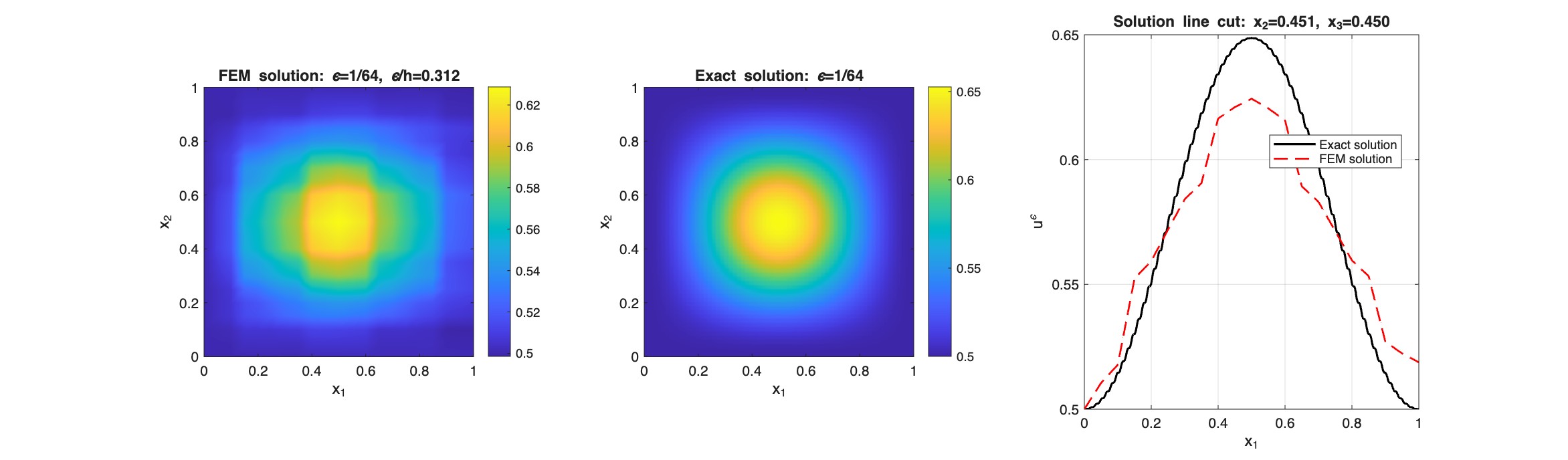}
		\caption{$\varepsilon=1/64$, for which $\varepsilon/h=0.3125$.}
		\label{fig:example1-eps64}
	\end{subfigure}
	\caption{Comparison of Finite element and exact microscopic solutions for $\varepsilon<h$ at $T=0.02$ on the plane $x_3=0.45$. In each subfigure, the left and middle panels show the finite element and exact solutions, respectively. The right panel compares their line cuts along $(x_1,0.45,0.45)$.}
	\label{fig:example1-small-eps}
\end{figure}

From Figures~\ref{fig:example1-small-eps} we observe that the finite element solution to the microscopic problem deteriorates as $\varepsilon/h$ decreases. This motivates us to study a homogenized model for the proposed equation \ref{eq:microscopic-model}.

\subsubsection*{Example 2: Approximation by the homogenized model}

Here, we verify that the homogenized problem approximates the limiting solution without resolving the microscopic scale. For the diagonal periodic tensor considered above, the cell problems give
\begin{align*}
\mathbf D^{\mathrm{eff}}(u)=(1+0.6|u|)
\operatorname{diag}(0.2,0.01,0.01),\qquad
\mathbf v^{\mathrm{eff}}=\mathbf 0.
\end{align*}

The homogenized manufactured terms are defined by
\begin{align*}
s_{\mathrm{MMS}}^0=
\frac{\partial u_{\mathrm{ex}}^0}{\partial t}
-\nabla\cdot\left(\mathbf D^{\mathrm{eff}}(u_{\mathrm{ex}}^0)
\nabla u_{\mathrm{ex}}^0\right)-f(u_{\mathrm{ex}}^0,x),
\end{align*}
and
\begin{align*}
\eta_{\mathrm{MMS}}^0=
\mathbf n\cdot\left(\mathbf D^{\mathrm{eff}}(u_{\mathrm{ex}}^0)
\nabla u_{\mathrm{ex}}^0\right)-g_N(u_{\mathrm{ex}}^0,x).
\end{align*}

Let $V_H$, $V_{H,0}$, and $V_{H,g}^n$ denote the corresponding piecewise linear finite element spaces on a macroscopic tetrahedral mesh $\mathcal T_H$.

\medskip
\noindent\textbf{Algorithm 2 (Semi-implicit FEM for the homogenized problem).}
Find $U_H^{0,n+1}\in V_{H,g}^{n+1}$ such that, for every $\varphi_H\in V_{H,0}$,
\begin{equation}
	\label{eq:algorithm-homogenized}
	\begin{aligned}
		\left(\frac{U_H^{0,n+1}-U_H^{0,n}}{\tau},\varphi_H\right)
		&+\left(\mathbf D^{\mathrm{eff}}(U_H^{0,n})
		\nabla U_H^{0,n+1},\nabla\varphi_H\right)
		+\left(L(U_H^{0,n},x)U_H^{0,n+1},\varphi_H\right)\\
		&=\left(P(U_H^{0,n},x),\varphi_H\right)
		+\left(s_{\mathrm{MMS}}^0(\cdot,t_n),\varphi_H\right)\\
		&\qquad+\left\langle
		g_N(U_H^{0,n},x)+\eta_{\mathrm{MMS}}^0(\cdot,t_n),
		\varphi_H\right\rangle_{\Gamma_N}.
	\end{aligned}
\end{equation}

In this example, we test two errors at $T=0.02$. That are 
\begin{align*}
E_{\mathrm{eff}}(\varepsilon)=
\frac{\|u_{\mathrm{ex}}^\varepsilon-u_{\mathrm{ex}}^0\|_{L^2(\Omega)}}
{\|u_{\mathrm{ex}}^0\|_{L^2(\Omega)}},
\qquad
E_{\mathrm{FEM}}(H)=
\frac{\|U_H^0-u_{\mathrm{ex}}^0\|_{L^2(\Omega)}}
{\|u_{\mathrm{ex}}^0\|_{L^2(\Omega)}}.
\end{align*}
The first error verifies the convergence of the microscopic manufactured solution to its limit. The second error measures the accuracy of Algorithm 2. We use $H=1/20$ and $\tau=5\times10^{-4}$.

\begin{figure}[!htbp]
	\centering
	\includegraphics[width=0.96\textwidth]
	{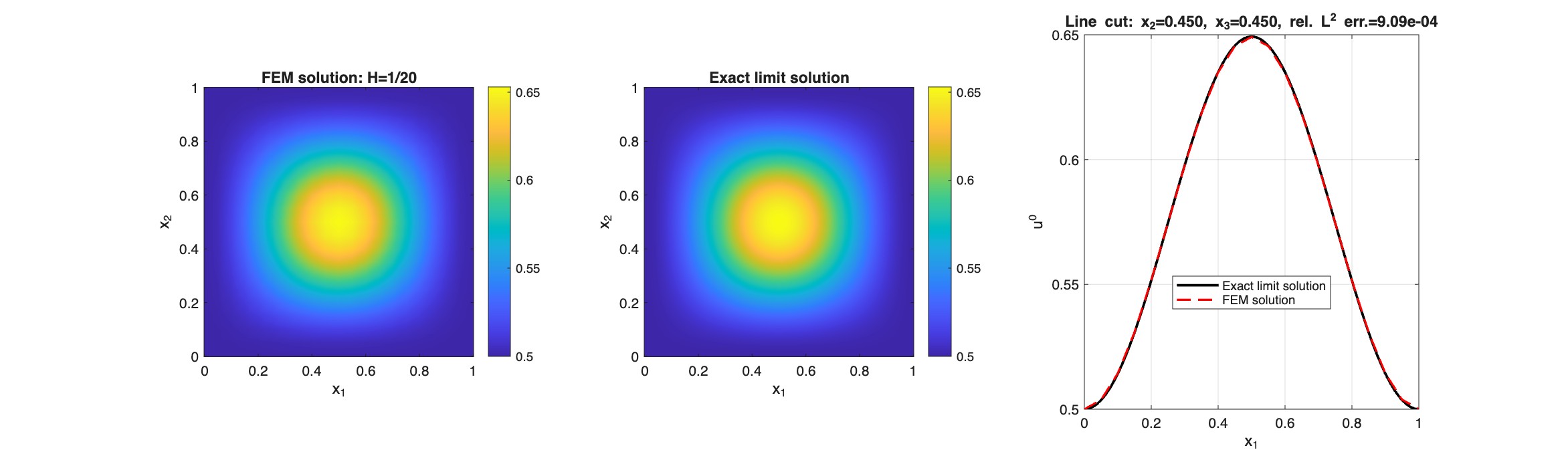}
	\caption{Homogenized finite element solution and exact limit solution at $T=0.02$ on the plane $x_3=0.45$, computed with $H=1/20$. The right panel compares the solutions along $(x_1,x_2,x_3)=(x_1,0.45,0.45)$.}
	\label{fig:example2-homogenized-solution}
\end{figure}

\begin{figure}[!htbp]
	\centering
	\includegraphics[width=0.60\textwidth]
	{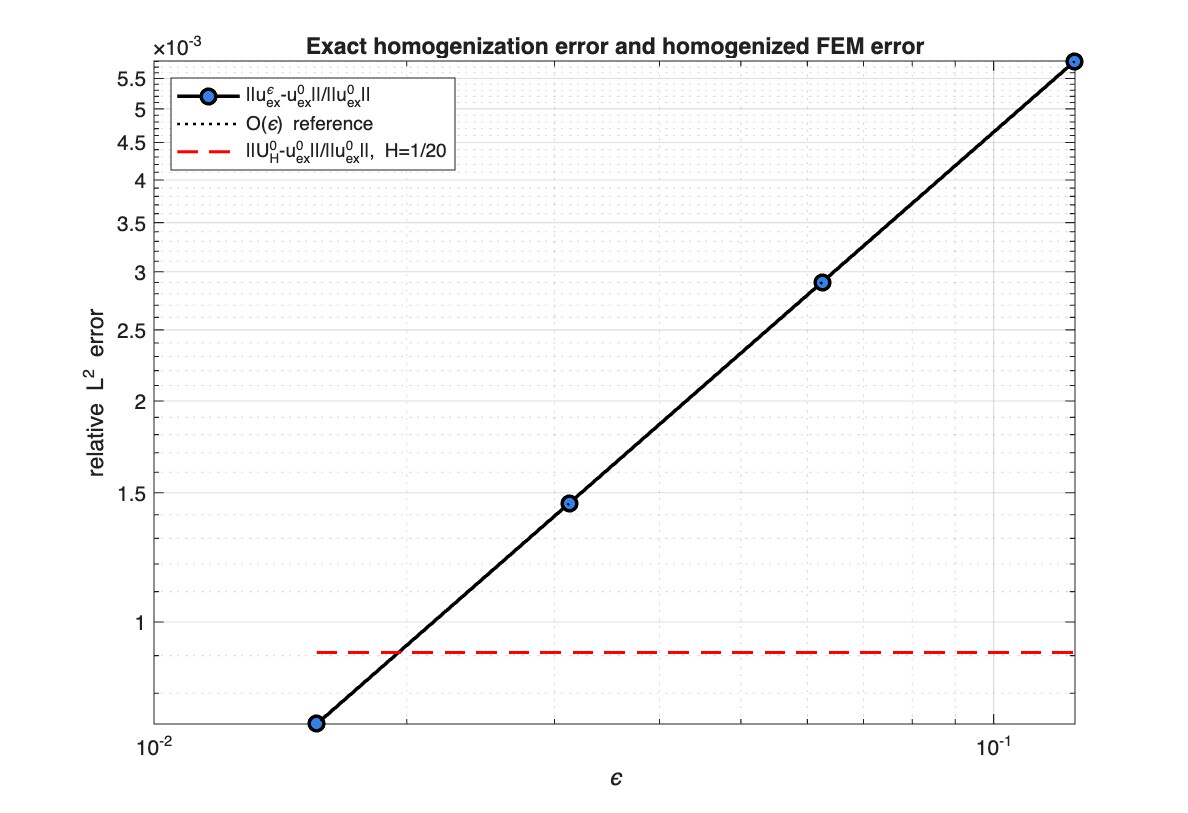}
	\caption{Relative homogenization error $E_{\mathrm{eff}}(\varepsilon)$ and homogenized finite element error $E_{\mathrm{FEM}}(H)$ at $T=0.02$. The dotted line represents the expected first-order rate $O(\varepsilon)$.}
	\label{fig:example2-errors}
\end{figure}

Figure~\ref{fig:example2-homogenized-solution} shows that the homogenized finite element and exact limit solutions are visually similar. Their line-cuts nearly coincide, and the relative $L^2$ error is approximately $9.09\times10^{-4}$.

Figure~\ref{fig:example2-errors} illustrate that $E_{\mathrm{eff}}(\varepsilon)$ decreases approximately linearly with $\varepsilon$. In fact, halving $\varepsilon$ approximately halves the error. This confirms the expected $O(\varepsilon)$ convergence. Meanwhile, the homogenized finite element error remains approximately $9.09\times10^{-4}$ because the macroscopic mesh is fixed. 

	\subsubsection*{Example 3: A rotating microscopic microtubule network}

Example 1 and Example 2 used a diagonal diffusion tensor and manufactured
solutions. We now consider a non-diagonal periodic tensor generated by a 
spatially rotating preferred direction. This example tests the cell-problem
calculation and the convergence for a solution
computed directly from the nonlinear transport equation.

For this experiment, we take $\Omega=Y=(0,1)^2$, $T=0.05$, and impose the
 condition
\begin{align*}
\mathbf n\cdot\left(\mathbf D^\varepsilon(u^\varepsilon,x)
\nabla u^\varepsilon-\mathbf v^\varepsilon(x)u^\varepsilon\right)=0
\qquad\text{on }\partial\Omega\times(0,T).
\end{align*}
No volume reaction or boundary source is included. The local microtubule
orientation is described by
\begin{align*}
\theta(y)=\frac{\pi}{6}+\frac{\pi}{9}
\sin(2\pi y_1)\sin(2\pi y_2),
\qquad
\mathbf e_{\parallel}(y)=
\begin{pmatrix}\cos\theta(y)\\ \sin\theta(y)\end{pmatrix},
\qquad
\mathbf e_{\perp}(y)=
\begin{pmatrix}-\sin\theta(y)\\ \cos\theta(y)\end{pmatrix}.
\end{align*}
The nonlinear microscopic diffusion and the divergence-free
velocity are given by
\begin{align}
\mathbf D^\varepsilon(u,x)
&=(1+0.6u)\mathbf A\left(\frac{x}{\varepsilon}\right),
\label{eq:example3-nonlinear-diffusion}\\
\mathbf A(y)&=D_{\parallel}\,
\mathbf e_{\parallel}(y)\otimes\mathbf e_{\parallel}(y)
+D_{\perp}\,
\mathbf e_{\perp}(y)\otimes\mathbf e_{\perp}(y),
\qquad
D_{\parallel}=0.08,\quad D_{\perp}=0.01 \label{eq:example3-periodic-tensor}\\
\mathbf v^\varepsilon(x)
&=\overline{\mathbf v}+0.05
\begin{pmatrix}
\sin(2\pi x_1/\varepsilon)\cos(2\pi x_2/\varepsilon)\\
-\cos(2\pi x_1/\varepsilon)\sin(2\pi x_2/\varepsilon)
\end{pmatrix},
\qquad
\overline{\mathbf v}=\begin{pmatrix}0.2\\0\end{pmatrix}.
\label{eq:example3-velocity}
\end{align}
Note that the  diffusion is eight times stronger along the local microtubule direction
than across it.
The oscillatory part of $\mathbf v^\varepsilon$ has zero cell average, and
hence $\mathbf v^{\mathrm{eff}}=\overline{\mathbf v}$. We prescribe the
localized initial concentration as
\begin{equation}
\label{eq:example3-initial-condition}
u_0(x)=0.1+0.8\exp\left(
-\frac{(x_1-0.30)^2+(x_2-0.50)^2}{0.08^2}\right).
\end{equation}

For $j=1,2$, the cell problem is defined by
\begin{equation}
\label{eq:example3-cell-problem}
\int_Y \mathbf A(y)\bigl(\mathbf e_j+\nabla_yw_j(y)\bigr)
\cdot\nabla_y\varphi(y)\,dy=0
\qquad
\text{for every }\varphi\in H^1_{\#}(Y)/\mathbb R,
\end{equation}
and the effective diffusion tensor is
\begin{align*}
    \mathbf D^{\mathrm{eff}}(u)=(1+0.6u)\mathbf A^{\mathrm{eff}}.
\end{align*}
where $ \mathbf A^{\mathrm{eff}}$ calculated from 
\begin{equation}
\label{eq:example3-effective-tensor}
\mathbf A^{\mathrm{eff}}\mathbf e_j
=\int_Y\mathbf A(y)
\bigl(\mathbf e_j+\nabla_yw_j(y)\bigr)\,dy.
\end{equation}
Continuous piecewise linear finite elements on a $96\times96$ periodic cell
mesh give
\begin{equation}
\label{eq:example3-computed-tensor}
\mathbf A^{\mathrm{eff}}\approx
\begin{pmatrix}
0.0572 & 0.0276\\
0.0276 & 0.0273
\end{pmatrix},
\qquad
\lambda\bigl(\mathbf A^{\mathrm{eff}}\bigr)
\approx\{0.0109,0.0736\}.
\end{equation}
The positive eigenvalues confirm that the computed tensor is positive
definite. Its nonzero off-diagonal entries retain the directional coupling
created by the rotating microscopic network.

\begin{figure}[!htbp]
	\centering
	\includegraphics[
	width=0.92\textwidth
	]{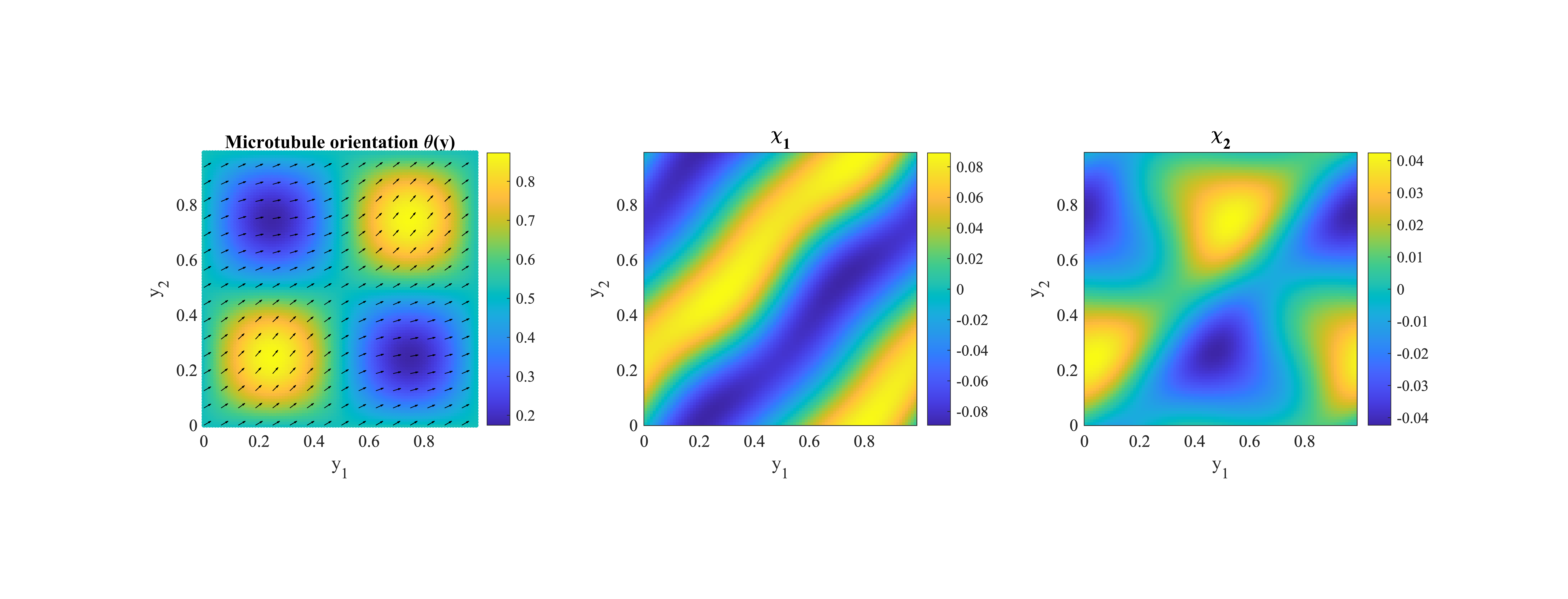}
	\caption{Periodic rotating microtubule geometry and numerical cell
		correctors. The left panel shows the angle field $\theta(y)$ and the local
		preferred directions; the middle and right panels show $w_1$ and
		$w_2$, respectively.}
	\label{fig:example3-cell-correctors}
\end{figure}

The microscopic and homogenized equations are discretized by continuous
piecewise linear finite elements and a semi-implicit Euler method. The
nonlinear mobility is evaluated at the previous time level. We use
$\tau=2.5\times10^{-4}$, so that the interval $[0,T]$ contains $200$ time
steps. The homogenized solution is computed on a fixed mesh with
$H=1/128$. For each microscopic scale, the microscopic mesh is chosen as
$h=\varepsilon/8$, giving eight mesh intervals per period.

At the final time, we measure the relative error
\begin{equation}
\label{eq:example3-relative-error}
E_{L^2}(\varepsilon)=
\frac{\|U_h^\varepsilon-U_H^0\|_{L^2(\Omega)}}
{\|U_H^0\|_{L^2(\Omega)}},
\end{equation}
where $U_H^0$ is interpolated onto the microscopic mesh. We also compare the
centers of mass. The numerical results are reported in
Table~\ref{tab:example3-convergence}.

\begin{table}[!htbp]
\centering
\caption{Microscopic-to-homogenized convergence at $T=0.05$.}
\label{tab:example3-convergence}
\begin{tabular}{ccccc}
\hline
$\varepsilon$ & $h$ & $E_{L^2}(\varepsilon)$ & observed rate
& center-of-mass error\\
\hline
$1/8$  & $1/64$  & $2.62895\times10^{-2}$ & --    & $1.46384\times10^{-5}$\\
$1/16$ & $1/128$ & $1.18450\times10^{-2}$ & $1.15$ & $4.57401\times10^{-6}$\\
$1/32$ & $1/256$ & $5.70606\times10^{-3}$ & $1.05$ & $3.58213\times10^{-6}$\\
\hline
\end{tabular}
\end{table}

\begin{figure}[!htbp]
	\centering
	\includegraphics[
	width=0.92\textwidth
	]{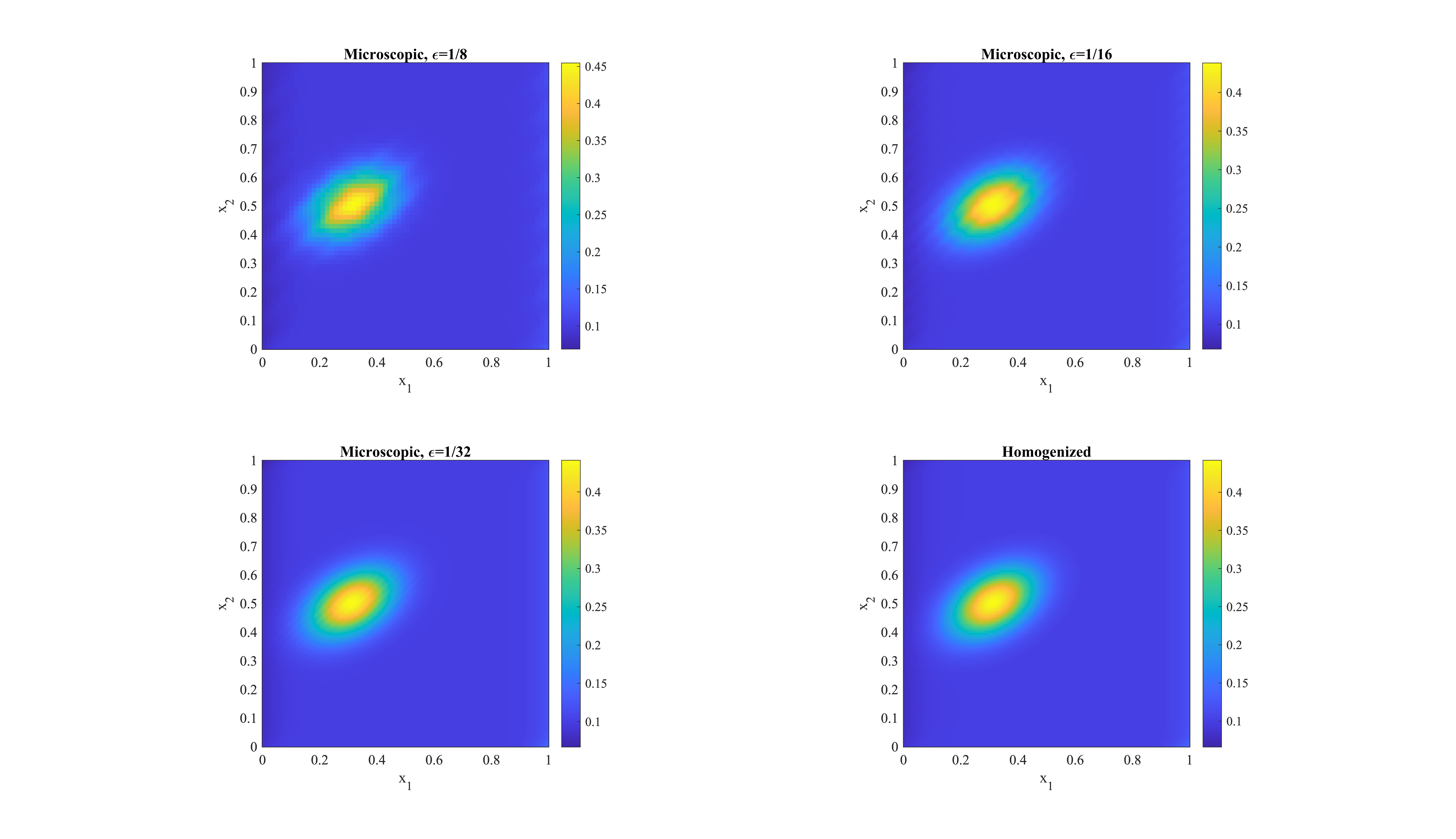}
	\caption{Microscopic finite element solutions for
		$\varepsilon\in\{1/8,1/16,1/32\}$ and the homogenized solution at
		$T=0.05$.} 
	\label{fig:example3-solutions}
\end{figure}

\begin{figure}[!htbp]
	\centering
	\includegraphics[
	width=0.5\textwidth
	]{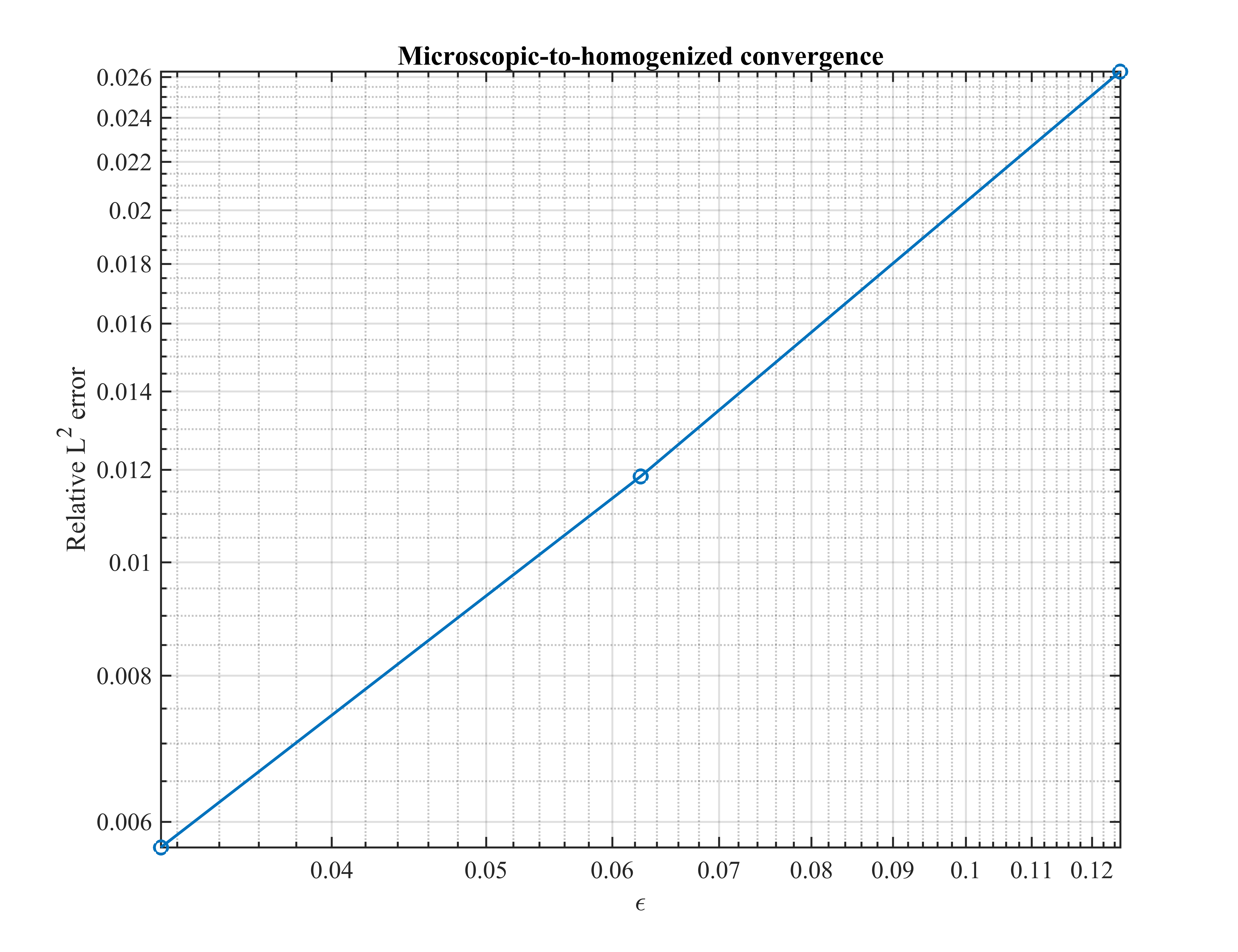}
	\caption{Relative $L^2$ error between the microscopic and homogenized
		finite element solutions.}
	\label{fig:example3-convergence}
\end{figure}

 Observe that the error is decreased by factors of  $2.22$ and $2.08$ when
$\varepsilon$ is halved. The corresponding observed rates are $1.15$ and
$1.05$. The average rate is $1.10$. This is consistent with
first-order convergence in the microscopic scale. The center-of-mass error
also decreases, and is of order $10^{-6}$ for the two smallest values
of $\varepsilon$. The covariance-matrix errors are
$5.71\times10^{-5}$, $6.10\times10^{-6}$, and $7.93\times10^{-6}$,
respectively. The slight increase in the last value is small compared with the
overall reduction and is consistent with the fixed macroscopic mesh and time
step imposing an error floor. Figures~\ref{fig:example3-solutions} and
\ref{fig:example3-convergence} provide a non-manufactured numerical
illustration of the homogenization result for a rotating anisotropic
microstructure.
	
\subsection{Part II: Applications of the homogenized model}

In this part, we use the homogenized model to investigate applications of intracellular vesicle transport. Here, the finite element solution $U_H^0$ represents the macroscopic vesicle concentration.

\subsubsection*{Example 4: Vesicle transport from a localized production region to the cell membrane}

In this example, we model vesicles that bud from the Golgi apparatus and are transported toward the cell membrane. This transport includes passive diffusion and motor-driven motion along cytoskeletal filaments; see \cite{schmoranzer2003role,khuc2012coupling,bressloff2013stochastic}.

We take $\Omega=(0,1)^3$ and $T=1.5$. The localized Golgi region is centered at $x_G=(0.2,0.5,0.5)$ and is represented by
\[
\rho_G(x)=\exp\left(-\frac{|x-x_G|^2}{\sigma_G^2}\right),\qquad \sigma_G=0.08.
\]
The nonlinear reaction term is given by
\[
f(u,x)=r(x)\frac{u}{1+u/K}-d_0\frac{u}{1+u/K_D},\qquad r(x)=d_0+r_G\rho_G(x),
\]
where
\[
d_0=0.5,\qquad r_G=350,\qquad K=0.1,\qquad K_D=0.05.
\]
Thus, $r(x)\geq d_0$ and $0<K_D\leq K$, and hence the reaction term satisfies the assumptions in the theoretical analysis. The large value of $r_G$ stems from the small size of the Golgi region. In fact, the localized production contribution at saturation satisfies
\[
r_GK\int_\Omega\rho_G(x)\,dx\approx0.1.
\]

Since $f(0,x)=0$, we prescribe a small initial vesicle concentration near the Golgi region:
\[
u_0(x)=C_0(1-x_1)\rho_G(x),\qquad \int_\Omega u_0(x)\,dx=2\times10^{-4},
\]
where $C_0>0$ is the normalization constant. The effective diffusion tensor is
\[
\mathbf D^{\mathrm{eff}}(u)=(1+u)\operatorname{diag}(D_1,D_2,D_3).
\]

The target membrane is $\Gamma_T=\{x\in\partial\Omega:x_1=1\}$. We impose the absorbing boundary condition
\[
u=0\qquad\text{on }\Gamma_T,
\]
and the zero total-flux condition
\[
\mathbf n\cdot\left(-\mathbf D^{\mathrm{eff}}(u)\nabla u+\mathbf v^{\mathrm{eff}}u\right)=0
\qquad\text{on }\partial\Omega\setminus\Gamma_T.
\]
Therefore, $\Gamma_D=\Gamma_T$ and $\Gamma_N=\partial\Omega\setminus\Gamma_T$.

We compare the following three effective transport mechanisms:
\[
\begin{array}{c|c|c}
	\text{Case} & (D_1,D_2,D_3) & \mathbf v^{\mathrm{eff}}\\ \hline
	\text{Passive isotropic} & (0.01,0.01,0.01) & (0,0,0)\\
	\text{Anisotropic diffusion} & (0.05,0.01,0.01) & (0,0,0)\\
	\text{Directed active transport} & (0.05,0.01,0.01) & (0.75,0,0)
\end{array}
\]
The first case represents passive isotropic diffusion. The second represents higher diffusion in the preferred direction $\mathbf e_1$. In the third case, we also include motor-driven transport toward the target membrane.

We approximate the homogenized problem using Algorithm 2 with $H=1/20$ and $\tau=10^{-2}$. We compute the intracellular vesicle mass and cumulative membrane delivery:
\[
M_{\mathrm{cell}}(t)=\int_\Omega U_H^0(x,t)\,dx,
\]
\[
M_{\mathrm{del}}(t)=\int_0^t\int_{\Gamma_T}
\mathbf n\cdot\left(
-\mathbf D^{\mathrm{eff}}(U_H^0)\nabla U_H^0
+\mathbf v^{\mathrm{eff}}U_H^0
\right)\,dS\,d\xi.
\]
In the finite element computation, we obtain the membrane delivery from the corresponding discrete outflow through the constrained nodes on $\Gamma_T$.

\begin{figure}[!htbp]
	\centering
	\includegraphics[width=0.8\textwidth]
	{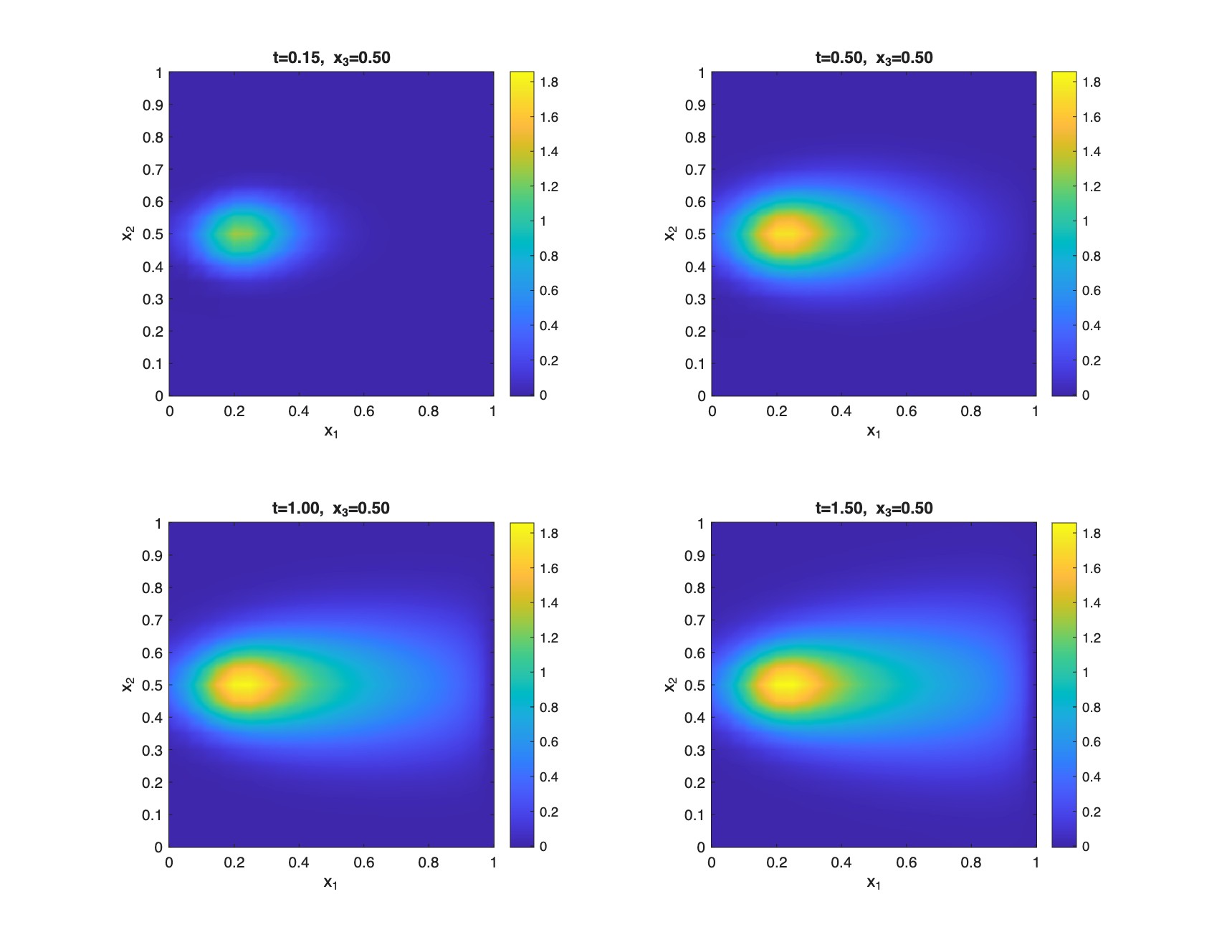}
	\caption{Evolution of the homogenized finite element solution for directed active transport on the plane $x_3=0.5$.}
	\label{fig:example3-snapshots}
\end{figure}

From Figure~\ref{fig:example3-snapshots}, we observe that the concentration is initially localized near the Golgi region. The localized reaction increases the vesicle concentration, while directed advection and anisotropic diffusion extend the distribution in the positive $x_1$ direction. At later times, a clear transport path forms between the Golgi region and the target membrane. The concentration remains high near $x_G$ because the localized reaction continuously produces vesicles in this region.

\begin{figure}[!htbp]
	\centering
	\includegraphics[width=\textwidth]
	{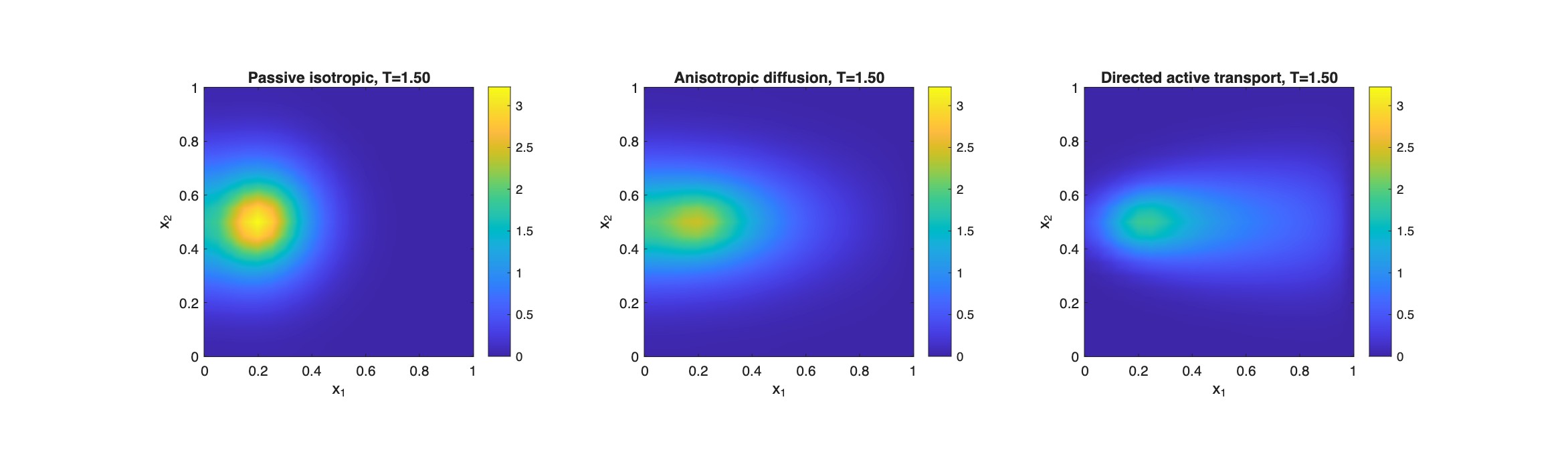}
	\caption{Homogenized finite element solutions at $T=1.5$ on the plane $x_3=0.5$ for passive isotropic diffusion, anisotropic diffusion, and directed active transport.}
	\label{fig:example3-comparison}
\end{figure}

From Figure~\ref{fig:example3-comparison}, we see that passive isotropic diffusion produces a concentration distribution localized near the Golgi region. Anisotropic diffusion spreads the vesicles farther in the $x_1$ direction. When directed advection is included, a clear transport path develops toward the target membrane. Moreover, the concentration near the production region is reduced because more vesicles are transported out of the cell.

\begin{figure}[!htbp]
	\centering
	\includegraphics[width=0.95\textwidth]
	{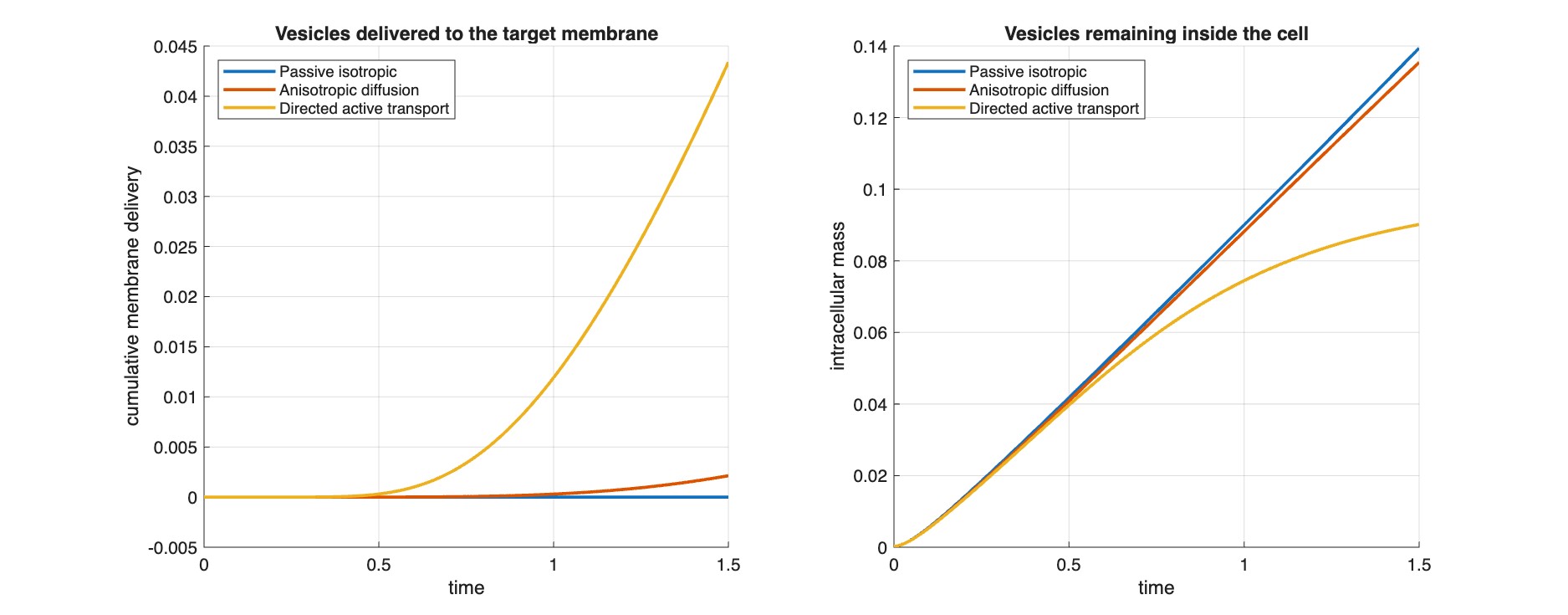}
	\caption{Cumulative delivery to the target membrane and total vesicle mass remaining inside the cell for the three effective transport mechanisms.}
	\label{fig:example3-delivery}
\end{figure}

Figure~\ref{fig:example3-delivery} shows that passive isotropic diffusion produces almost no membrane delivery during the simulated time interval. Anisotropic diffusion increases the delivered amount slightly. Meanwhile, directed active transport delivers approximately $4.3\times10^{-2}$ units of vesicle mass by $T=1.5$. The intracellular mass increases in all three cases because of the localized production mechanism. However, it is lower in the directed-transport case because more vesicles are delivered to the target membrane. These results show the importance of directional active transport for efficient vesicle delivery.

\subsubsection*{Example 5: Effect of cytoskeletal disruption on vesicle transport}

We next investigate how disruption of the cytoskeletal network affects vesicle delivery. Experimental and computational studies indicate that cytoskeletal organization and macromolecular crowding can significantly affect motor-driven intracellular transport \cite{ando2015cytoskeletal,nettesheim2020macromolecular}.

We use the same domain, reaction term, initial condition, absorbing boundary condition, mesh, and time-step size as in Example 4. To study the effect of cytoskeletal disruption, we introduce a dimensionless health factor $\chi\in[0,1]$. Here, $\chi=1$ represents a normal cytoskeleton and $\chi=0$ represents severe disruption. The effective velocity and diffusion tensor are given by
\[
\mathbf v_\chi^{\mathrm{eff}}=0.75\chi\,\mathbf e_1,\qquad
\mathbf D_\chi^{\mathrm{eff}}(u)
=(1+u)\operatorname{diag}(0.01+0.04\chi,0.01,0.01).
\]
We consider the following three cases:
\[
\begin{array}{c|c|c|c}
	\text{Case} & \chi & (D_1,D_2,D_3) & \mathbf v_\chi^{\mathrm{eff}}\\ \hline
	\text{Normal cytoskeleton} & 1 & (0.05,0.01,0.01) & (0.75,0,0)\\
	\text{Partially disrupted} & 0.4 & (0.026,0.01,0.01) & (0.30,0,0)\\
	\text{Severely disrupted} & 0 & (0.01,0.01,0.01) & (0,0,0)
\end{array}
\]
Thus, decreasing $\chi$ simultaneously reduces motor-driven transport and the diffusion anisotropy associated with the preferred cytoskeletal direction.

\begin{figure}[!htbp]
	\centering
	\includegraphics[width=\textwidth]
	{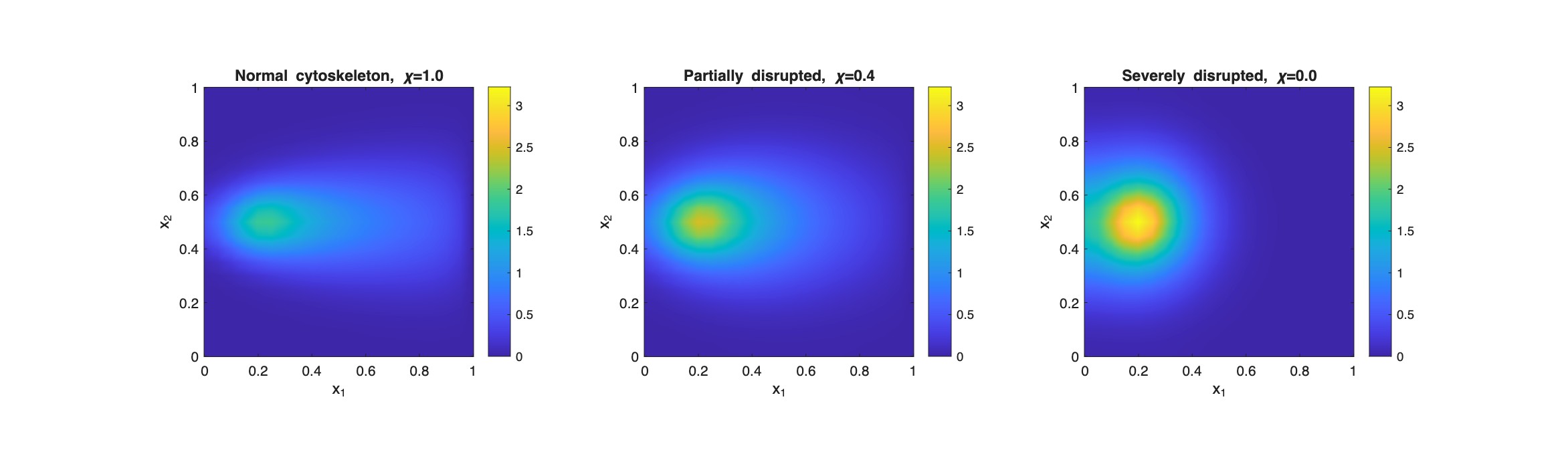}
	\caption{Homogenized finite element solutions at $T=1.5$ on the plane $x_3=0.5$ for the normal, partially disrupted, and severely disrupted cytoskeletons.}
	\label{fig:example4-concentration}
\end{figure}

From Figure~\ref{fig:example4-concentration}, we observe that the normal cytoskeleton creates a clear transport path from the Golgi region toward the target membrane. Partial disruption weakens this transport path and increases the concentration near the production region. Under severe disruption, directed transport disappears, and the vesicle concentration remains localized near $x_G$.

\begin{figure}[!htbp]
	\centering
	\includegraphics[width=0.95\textwidth]
	{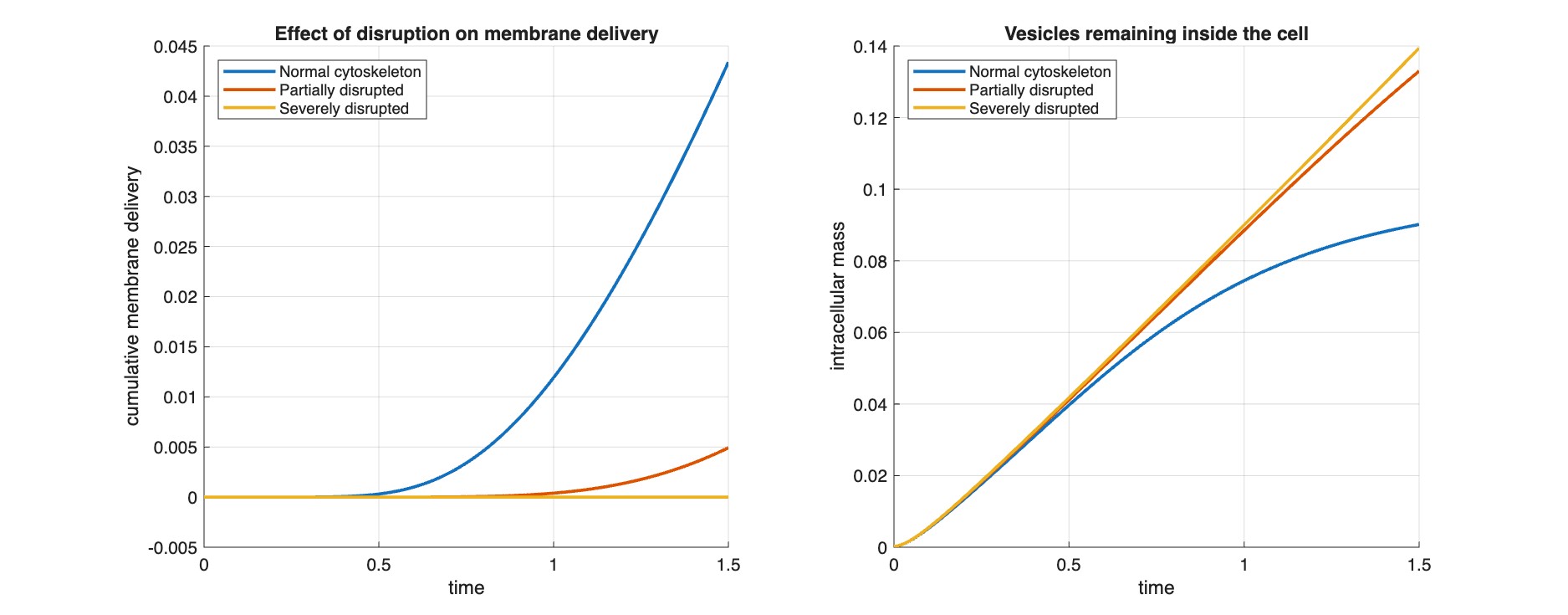}
	\caption{Effect of cytoskeletal disruption on cumulative membrane delivery and total vesicle mass remaining inside the cell.}
	\label{fig:example4-metrics}
\end{figure}

From Figure~\ref{fig:example4-metrics}, we see that the normal cytoskeleton delivers approximately $4.3\times10^{-2}$ units of vesicle mass to the target membrane by $T=1.5$. Under partial disruption, the delivered amount decreases to approximately $2\times10^{-3}$, while severe disruption produces almost no membrane delivery. Correspondingly, the intracellular mass at the final time increases from approximately $0.09$ for the normal cytoskeleton to approximately $0.14$ for the severely disrupted cytoskeleton. Therefore, cytoskeletal disruption delays membrane delivery and increases intracellular vesicle accumulation.
	
\section{Conclusion and discussion}
\label{sec:conclusion}

We studied a nonlinear anisotropic advection--diffusion multiscale model for vesicle transport in a periodically structured microtubule network. We established the weak solvability and weak--strong uniqueness of the microscopic model and rigorously derived its homogenization limit. In addition, we conducted several numerical studies to investigate the vesicle transport dynamics.

To prove the existence of a weak solution, we first linearized the problem and derived a priori estimates, and established positivity of the auxiliary problem. Subsequently, with the help of the  Moser iteration technique, we obtained a global $L^\infty$ bound. Using these results and the Schauder fixed-point argument, we established the existence of a non-negative bounded weak solution. Due to the strong nonlinearity of the diffusion coefficient, the standard energy method does not directly yield uniqueness of weak solutions. Therefore, we proved uniqueness only in the sense of weak--strong uniqueness.

We then rigorously derived the effective model by the two-scale convergence method. Since we have nonlinearity in the diffusion, reaction, and boundary terms, we use the strong two-scale convergence and related compactness results. We obtain the effective advection velocity as the average of the microscopic velocity over the periodic cell and characterize the effective diffusion tensor by elliptic cell problems. Moreover, the effective diffusion preserves the concentration dependence of the microscopic problem.

The numerical experiments verify the homogenization result. Furthermore, based on the manufactured solution tests and the rotating-microtubule example, we notice first-order convergence with respect to $\varepsilon$. The application examples show that the anisotropic diffusion and motor-driven advection enhance vesicle delivery. Also, cytoskeletal disruption delays transport and promotes intracellular accumulation.

Our model assumes a periodic microstructure. In real-world scenarios, the microtubule network can have defects, branching, or random orientation. As an extension to this work, we aim to obtain an effective model in the non-periodic case. 
\section*{Acknowledgement}
The work of V.R. is supported by the Deutsche Forschungsgemeinschaft (DFG, German Research Foundation) – Project-ID 258734477 – SFB 1173 and under Germany's Excellence Strategy – EXC-2047/2 – 390685813. The research activity of L.V. is partially supported by the NSF grant DMS-2530211

	\bibliographystyle{abbrv}
	\bibliography{mybib}

\end{document}